\documentclass[a4paper,12pt]{amsart}

\usepackage{amsfonts}
\usepackage{amsmath}
\usepackage{amssymb}
\usepackage{graphicx}

\usepackage[usenames]{color}
\usepackage[colorlinks]{hyperref}
\usepackage{microtype}

\newtheorem{thm}{Theorem}[section]
\newtheorem{lem}[thm]{Lemma}
\newtheorem{prop}[thm]{Proposition}
\newtheorem{cor}[thm]{Corollary}

\theoremstyle{definition}

\theoremstyle{remark}
\newtheorem{rem}{Remark}[section]
\newtheorem{defn}{Definition}
\newtheorem{exam}[rem]{Example}
\numberwithin{equation}{section}

\def\d{\mathrm d}

\let\Re\relax
\DeclareMathOperator{\Re}{Re}

\def\e{\mathrm e}

\begin{document}

\title[Wave equations with singular coefficients on Riemannian manifolds]{Wave equations with singular coefficients on compact Riemannian manifolds}

\author[M. Bekiri]{Mohamed Bekiri}
\address{
  Mohamed Bekiri:
  \endgraf
  Laboratory of Geomatics, Ecology and Environment (LGEO2E)
  \endgraf
  University Mustapha Stambouli of Mascara, 29000 Mascara
  \endgraf
  Algeria
  \endgraf
  {\it E-mail address:} {\rm bekiri03@yahoo.fr, mohamed.bekiri@univ-mascara.dz}
}

\author[M. Ruzhansky]{Michael Ruzhansky}
\address{
  Michael Ruzhansky:
  \endgraf
  Department of Mathematics: Analysis, Logic and Discrete Mathematics
  \endgraf
  Ghent University, Krijgslaan 281, Building S8, B 9000 Ghent
  \endgraf
  Belgium
  \endgraf
  and
  \endgraf
  School of Mathematical Sciences
  \endgraf
  Queen Mary University of London
  \endgraf
  United Kingdom
  \endgraf
  {\it E-mail address:} {\rm michael.ruzhansky@ugent.be}
}

\author[M. Sebih]{Mohammed Elamine Sebih}
\address{
  Mohammed Elamine Sebih:
  \endgraf
  Laboratory of Geomatics, Ecology and Environment (LGEO2E)
  \endgraf
  University Mustapha Stambouli of Mascara, 29000 Mascara
  \endgraf
  Algeria
  \endgraf
  {\it E-mail address:} {\rm sebihmed@gmail.com, ma.sebih@univ-mascara.dz}
}

\author[N. Tokmagambetov ]{Niyaz Tokmagambetov}
\address{
  Niyaz Tokmagambetov:
  \endgraf 
    al--Farabi Kazakh National University
  \endgraf
  71 al--Farabi ave., 050040 Almaty, Kazakhstan
  \endgraf
  and
  \endgraf   
  Institute of Mathematics and Mathematical Modeling
  \endgraf
  125 Pushkin str., 050010 Almaty, Kazakhstan
  \endgraf  
  {\it E-mail address:} {\rm tokmagambetov@math.kz}
  }

\thanks{This research was funded by the Science Committee of the Ministry of Education and Science of the Republic of Kazakhstan (Grant No. AP27508473), by the Methusalem programme of the Ghent University Special Research Fund (BOF) (Grant number 01M01021). MR is also supported by EPSRC grant UKRI3645 and by FWO grant G083525N}


\begin{abstract}
In this paper, we continue our series of works devoted to demonstrating the applicability of the concept of very weak solutions in various settings. We consider a wave model with irregular coefficients, including, in particular, coefficients of $\delta$-type. Such coefficients are not, in general, functions in the classical sense and therefore prevent the direct application of standard well-posedness theories. The framework of very weak solutions provides a natural approach to this class of problems by allowing the coefficients and, more generally, the data of the equation to be distributions. We formulate the corresponding Cauchy problem on a compact Riemannian manifold and introduce a suitable regularisation procedure adapted to the underlying geometric structure. In contrast to the Euclidean setting, where regularisation is naturally defined by convolution with Friedrichs mollifiers, a general Riemannian manifold does not possess a global translation structure. We therefore employ a regularisation based on the exponential map, which allows the local Euclidean structure of the tangent spaces to be incorporated into the construction while preserving the geometric nature of the problem. Using this regularisation, we associate to the irregular Cauchy problem a family of regularised problems with smooth coefficients and data. We then prove the existence of a very weak solution and establish its uniqueness in a suitable sense. Moreover, we show that the very weak solution converges to the classical solution whenever the latter exists.

\end{abstract}

\maketitle

\section{Introduction}
In the present paper we analyse the following Cauchy problem:
\begin{equation}\label{Equation intro}
    \bigg\lbrace
    \begin{array}{l}
    u_{tt}(t,x) + \Delta_g u(t,x) + a(x)u(t,x) + b(x)u_{t}(t,x)= 0,\\
    u(0,x)=u_{0}(x),\quad u_{t}(0,x)=u_{1}(x),
    \end{array}
\end{equation}
 where $(t,x)\in [0,T]\times M$, $(M,g)$ is a smooth compact Riemannian manifold of dimension $d$ without boundary, and $\Delta _{g}:=-\operatorname{div}_{g}(\nabla_g )$ is the (non-negative) Laplace--Beltrami operator. It is well known that many partial differential equations originate from geometric problems, such as the Yamabe problem \cite{Yam60}, where finding a conformal deformation of the metric $g$ of the form $\tilde{g}=u^{\frac{4}{d-2}}g$ (with $u\in C^{\infty}(M)$, $u>0$) is reduced to solving an elliptic partial differential equation. For more details concerning this problem, we refer the interested reader to the classical paper of Lee and Parker \cite{LP87}. This inspired many mathematicians to consider partial differential equations on Riemannian manifolds.

Although the underlying Riemannian manifold is assumed to be smooth, the coefficients appearing in a partial differential equation may possess only limited regularity. Such irregularities may arise when the coefficients describe heterogeneous or discontinuous media, spatially varying material properties, or other phenomena in which smoothness cannot be naturally assumed. This motivates the study of PDEs with irregular coefficients on smooth Riemannian manifolds, where one has to deal simultaneously with the analytical difficulties caused by the lack of regularity of the coefficients and data, and with the intrinsic geometry of the underlying space. While the theory of PDEs with rough coefficients is relatively well developed in the Euclidean setting, its extension to Riemannian manifolds requires tools that respect the geometric structure, particularly when regularisation and approximation procedures are involved.

Our aim in this work is to study the Cauchy problem \eqref{Equation intro} on a smooth compact Riemannian manifold where the coefficients and initial data are allowed to have low regularity, including, as a model example, singular distributions such as the Dirac delta distribution and its appropriately defined powers. This introduces an additional difficulty, since the presence of distributional coefficients may prevent the equation from having a meaningful formulation in the classical or even in the standard distributional framework. In particular, products involving distributions are, in general, not well defined (see \cite{Sch54}). Consequently, it is necessary to introduce an appropriate notion of solution and to specify precisely the sense in which equation \eqref{Equation intro} is understood.

In 2015, Garetto and Ruzhansky \cite{GR15} introduced the concept of a \emph{very weak solution}, providing a framework for partial differential equations whose coefficients and initial data possess low regularity. This approach is particularly suitable for problems involving products of distributions, thus overcoming the issue highlighted by Schwartz's impossibility result \cite{Sch54}. Since the original work \cite{GR15}, the theory of very weak solutions has been developed in a variety of settings. It has been applied to abstract mathematical problems, as in \cite{CRT21,CRT22a,CRT22b}, as well as to various physical models, see, for instance, \cite{RT17a,RT17b,Gar21}. Applications to numerical modelling have also been investigated in \cite{MRT19,ART19,ARST21a,ARST21b,ARST21c}, while the propagation of singularities of coefficients in very weak solutions was studied in \cite{SW22}. Further developments can be found in \cite{GLO21,BLO22,RSY24,RY22,CDRT23}.

A fundamental ingredient in the theory of very weak solutions is the regularisation of irregular coefficients and data. In the Euclidean setting, this is naturally achieved by convolution with Friedrichs-type mollifiers. The translation structure of the Euclidean space makes such a construction particularly convenient. A similar approach is also available on graded Lie groups, where the underlying group structure provides an appropriate replacement for Euclidean translations; see, for example, \cite{CRT21,CRT22a,CRT22b}. On a general Riemannian manifold, however, there is no global translation structure and, consequently, no canonical convolution operation analogous to the Euclidean one. It is therefore necessary to construct a regularisation procedure that is compatible with the geometry of the manifold while retaining the properties required in the theory of very weak solutions.

In the present work, we employ a regularisation based on the exponential map. More precisely, the vector-space structure of each tangent space $T_xM$ allows one to introduce a Friedrichs-type mollification in the tangent space and then transport it to the manifold through the exponential map. This construction provides a geometrically adapted regularisation. We prove that it converges in the natural topologies, preserves positivity, and yields moderate nets for arbitrary distributions.

The main purpose of this work is therefore to extend the theory of very weak solutions to the setting of compact Riemannian manifolds with distributional coefficients and data. In particular, we establish the existence of very weak solutions to \eqref{Equation intro} and investigate their uniqueness in a suitable sense. We also study the relation between very weak solutions and classical solutions whenever the latter exist. In this way, our results extend the analysis developed in the Euclidean setting in \cite{RST24} to the more general geometric framework of compact Riemannian manifolds. A central aspect of this extension is the construction and analysis of an exponential-map-based regularisation adapted to the Riemannian structure. This regularisation is not new in itself; rather, it provides a natural replacement for the classical Euclidean Friedrichs regularisation in the manifold setting.

\section{Preliminaries}
For the reader's convenience, we first introduce the notation and recall the basic notions that will be used throughout the paper. A large part of the analytical machinery available in the Euclidean space $\mathbb{R}^d$, including Sobolev spaces, embedding theorems, and interpolation inequalities, admits natural extensions to smooth Riemannian manifolds. The interested reader is referred to \cite{Aub76,Aub98,Heb96,Heb97,KN63} for a more detailed exposition.
\subsection{Notation}
\begin{itemize}
\item The notation $f\lesssim h$ means that there exists a positive constant $C$ such that $f \leq Ch$, where $C$ does not depend on $f$, $h$ or on the regularisation parameter $\varepsilon$; it may depend on $(M,g)$, $T$ and on the fixed mollifier.
    \item We define
    \begin{equation*}
        \Vert u(t,\cdot)\Vert_1 := \Vert u(t,\cdot)\Vert_{L^2(M)} + \Vert \nabla_g u(t,\cdot)\Vert_{L^2(M)} + \Vert u_t(t,\cdot)\Vert_{L^2(M)},
    \end{equation*}
    and
    \begin{align*}
        \Vert u(t,\cdot)\Vert_2 := \Vert u(t,\cdot)\Vert_{L^2(M)} + \Vert \nabla_g u(t,\cdot)\Vert_{L^2(M)} & + \Vert \Delta_g u(t,\cdot)\Vert_{L^2(M)} \\
        &+ \Vert u_t(t,\cdot)\Vert_{L^2(M)} + \Vert \nabla_g u_t(t,\cdot)\Vert_{L^2(M)}.
    \end{align*}
    \item All functions are complex-valued unless stated otherwise; coefficients are real-valued.
\end{itemize}
\subsection{Analysis on Riemannian manifolds}
Let $(M,g)$ be a smooth Riemannian manifold of dimension $d$.
\begin{itemize}
\item Let $(U,\varphi)$ be a local coordinate chart on $M$, where $U\subset M$ is open and $\varphi=(x^1,\ldots,x^d):U\to \varphi(U)\subset \mathbb R^d$ is a diffeomorphism. The Riemannian metric is written as
\begin{equation*}
    g= g_{ij}\,\d x^i\otimes \d x^j,
\end{equation*}
where $g_{ij}=g(\frac{\partial}{\partial x^i},\, \frac{\partial}{\partial x^j})$ and the matrix $(g_{ij})_{i,j=1,\cdots, d}$ is symmetric and positive definite. Here and throughout, the Einstein summation convention over repeated indices is assumed.
\item The Levi--Civita connection is given by
\begin{equation*}
    \nabla_\frac{\partial}{\partial x^i}\frac{\partial}{\partial x^j}=\Gamma^k_{ij}\frac{\partial}{\partial x^k},
\qquad
    \Gamma_{ij}^{k}
=
\frac{1}{2}g^{k\ell}
\left(
\frac{\partial g_{j\ell}}{\partial x^i}
+
\frac{\partial g_{i\ell}}{\partial x^j}
-
\frac{\partial g_{ij}}{\partial x^\ell}
\right).
\end{equation*}
\item The Riemannian measure associated with $g$ is locally given by
\begin{equation*}
    \d v_g=\sqrt{\det(g_{ij})}\,\d x^1\cdots \d x^d.
\end{equation*}
\item The Riemannian gradient $\nabla_g u$ is defined by $g(\nabla_g u,X)=du(X)$ for every vector field $X$ on $M$. In local coordinates,
\begin{equation*}
    \nabla_g u
  =g^{ij}\frac{\partial u}{\partial  x^i}\frac{\partial}{\partial x^j}.
\end{equation*}
\item The Laplace--Beltrami operator is defined, for $u \in C^\infty(M)$, by
\begin{equation*}
    \Delta_g u
  =-\operatorname{div}_g(\nabla_g u)
  =-\frac{1}{\sqrt{|g|}}
\frac{\partial}{\partial x^i}\!\left(\sqrt{|g|}\,g^{ij}\frac{\partial u}{\partial x^j}\right).
\end{equation*}
\item For $1\leq p<\infty$, $L^p(M)$ is the space of measurable functions $u$ with
\begin{equation*}
    \|u\|_{L^p(M)}
=\left(\int_M |u|^p\,\d v_g\right)^{1/p}<\infty,
\end{equation*}
and $L^\infty(M)$ is endowed with the norm $\|u\|_{L^\infty(M)}=\operatorname*{ess\,sup}_{M}|u|$, the essential supremum being taken with respect to $\d v_g$. These are Banach spaces, and $L^2(M)$ is a Hilbert space with inner product
\begin{equation*}
    \langle u,v\rangle_{L^2(M)}
=\int_M u\overline{v}\,\d v_g .
\end{equation*}
Since $M$ is compact, $L^q(M)\subset L^p(M)$ continuously for $p\le q$.
\item Let $k\in\mathbb{N}$. The Sobolev space $H^k(M)$ consists of all $u\in L^2(M)$ such that $\int_M |\nabla_g^j u|_g^2\,\d v_g<\infty$ for $j=1,\ldots,k$, where $\nabla_g^j u$ denotes the $j$-th covariant derivative of $u$. In local coordinates, $\nabla_g^j u=(\nabla_g^j u)_{i_1\cdots i_j}\,\d x^{i_1}\otimes\cdots\otimes \d x^{i_j}$, and the pointwise norm is
\begin{equation*}
    |\nabla_g^j u|^2_g
  =
  g^{i_1k_1}\cdots g^{i_jk_j}
  (\nabla_g^j u)_{i_1\cdots i_j}
  \overline{(\nabla_g^j u)_{k_1\cdots k_j}}.
\end{equation*}
The space $H^k(M)$ is endowed with the norm
\begin{equation*}
    \|u\|^2_{H^k(M)}
=
\sum_{j=0}^{k}
\int_M
|\nabla_g^j u|_g^2\, \d v_g ;
\end{equation*}
in particular, $\|u\|^2_{H^1(M)}=\|u\|^2_{L^2(M)}+\|\nabla_gu\|^2_{L^2(M)}$. By elliptic regularity, $\|u\|_{H^2(M)}\simeq\|u\|_{L^2(M)}+\|\Delta_gu\|_{L^2(M)}$, and $u\in H^1(M)$ with $\Delta_gu\in L^2(M)$ implies $u\in H^2(M)$.
\item If $0\leq k<\frac{d}{2}$, the Sobolev embedding $H^k(M)\hookrightarrow L^p(M)$ is continuous for $2\leq p\leq\frac{2d}{d-2k}$ and compact for $2\leq p<\frac{2d}{d-2k}$; moreover $H^{k+m}(M)\hookrightarrow C^k(M)$ for $m>d/2$. The space $C^\infty(M)$ is dense in $H^k(M)$.
\item Following \cite{DR14a,DR14b,DR18} (see also \cite{DRT17} for manifolds with boundary), we use the spectral decomposition of the Laplace--Beltrami operator as a substitute for the Fourier transform. The spectrum of $\Delta _{g}$ is discrete and consists of eigenvalues
\begin{equation*}
    0=\lambda_0<\lambda_1< \lambda_2< \cdots\to\infty,
\end{equation*}
each of finite multiplicity $d_j$. There exists a complete orthonormal basis $\{\phi_j^k\}_{j\geq 0,\,1\leq k\leq d_j}$ of $L^2(M)$ consisting of smooth eigenfunctions, satisfying for every $j\geq 0$
\begin{equation*}
    \Delta_g\phi_j^k=\lambda_j\phi_j^k,
\qquad 1\leq k\leq d_j.
\end{equation*}
For $f\in L^2(M)$ we write $\widehat{f}(j,k):= \langle f,\phi_j^k\rangle_{L^2(M)}$, and the spectral Fourier transform of $f$ is
\begin{equation*}
\widehat f(j)=\bigl(\widehat f(j,1),\ldots,\widehat f(j,d_j)\bigr)^{\top}\in\mathbb C^{d_j},\qquad j\in\mathbb N_0 .
\end{equation*}
Then
\begin{equation*}
    f=
\sum_{j=0}^{\infty}\sum_{k=1}^{d_j}
\widehat f(j,k)\phi_j^k\quad\text{in }L^2(M),
\end{equation*}
and 
\begin{equation*}
    \|f\|_{L^2(M)}^2
=
\sum_{j=0}^{\infty}\sum_{k=1}^{d_j}
|\widehat f(j,k)|^2 =: \| \widehat{f} \|_{\ell^2(\mathbb N_0, \Sigma)}^{2},
\end{equation*}
which is the Parseval--Plancherel identity; here $\ell^2(\mathbb N_0,\Sigma)$ denotes the Hilbert space of sequences $h=(h(j))_{j\ge0}$ with $h(j)\in\mathbb C^{d_j}$ and $\|h\|^2_{\ell^2(\mathbb N_0,\Sigma)}=\sum_{j,k}|h(j,k)|^2<\infty$. Thus $\mathcal F_g:L^2(M)\to \ell^2(\mathbb N_0,\Sigma)$ is unitary. For $s\in\mathbb R$, the Sobolev spaces on $M$ can be characterised by
\begin{equation*}
    \|f\|_{H^s(M)}^2
\simeq
\sum_{j=0}^{\infty}\sum_{k=1}^{d_j}
(1+\lambda_j)^s|\widehat f(j,k)|^2 ,
\end{equation*}
and $H^{-s}(M)$ is the dual of $H^s(M)$. Since $M$ is compact, every distribution on $M$ belongs to some $H^{-s}(M)$, $s\in\mathbb N_0$.
\end{itemize}

\begin{rem}
For $f\in H^2(M)$, we have $\widehat{\Delta_g f}(j,k)=\lambda_j\widehat f(j,k)$ for all $j\in\mathbb N_0$ and $1\leq k\leq d_j$. Hence the action of $\Delta_g$ in the spectral variables reduces to multiplication by the eigenvalues.
\end{rem}

We also recall the H\"older and Sobolev inequalities in the Riemannian setting.
\begin{prop}[see \cite{Heb96}]\label{Holder inequality}
    Let $r,p,q\in (0,\infty]$ be such that $\frac{1}{r}=\frac{1}{p} + \frac{1}{q}$. If $f\in L^{p}(M)$ and $h\in L^{q}(M)$, then $fh\in L^{r}(M)$ and
    \begin{equation*}
        \Vert fh\Vert_{L^r(M)}\leq \Vert f\Vert_{L^p(M)}\Vert h\Vert_{L^q(M)}.
    \end{equation*}
\end{prop}

\begin{prop}[see \cite{Heb96}]\label{Prop. Sobolev estimate}
Let $(M,g)$ be a compact smooth Riemannian manifold of dimension $d> 2$. There exists a constant $C>0$, depending on $(M,g)$, such that, for every $u\in H^1(M)$,
\begin{equation*}
    \|u\|_{L^{2^\sharp}(M)}
\leq
C \| u \|_{H^1(M)},\qquad 2^\sharp=\frac{2d}{d-2}.
\end{equation*}
\end{prop}
\begin{cor}\label{cor:Ld}
Let $d>2$. For $c\in L^d(M)$ and $u\in H^1(M)$,
\begin{equation*}
\|cu\|_{L^2(M)}\le C\|c\|_{L^d(M)}\|u\|_{H^1(M)},\qquad \|c^{1/2}u\|_{L^2(M)}^2\le C\|c\|_{L^{d}(M)}\|u\|_{H^1(M)}^2\ \text{ if } c\ge0.
\end{equation*}
\end{cor}
\begin{proof}
Use Proposition \ref{Holder inequality} with $\frac12=\frac1d+\frac1{2^\sharp}$, Proposition \ref{Prop. Sobolev estimate}, and, for the second estimate, $\|c^{1/2}u\|_{L^2}^2\le\|c\|_{L^{d/2}}\|u\|_{L^{2^\sharp}}^2\lesssim\|c\|_{L^d}\|u\|^2_{H^1}$.
\end{proof}
We also recall the integration by parts formula on a closed Riemannian manifold: for $u\in H^2(M)$ and $v\in H^1(M)$,
\begin{equation*}
      \int_M \Delta_g u\,\overline v\,\d v_g
  =\int_M g(\nabla_g u,\nabla_g\overline v)\,\d v_g .
\end{equation*}

\subsection{Duhamel's principle}
Duhamel's principle is not intrinsically tied to the Euclidean setting. It extends naturally to Riemannian manifolds. We present below a proof of the particular version that will be used repeatedly throughout the paper. For more general formulations and applications, we refer the reader to \cite{ER18,Paz83} and \cite{SSA26}. Consider the Cauchy problem
\begin{equation}\label{Equation Duhamel}
    \left\lbrace
    \begin{array}{l}
    u_{tt}(t,x)+\lambda(x)u_{t}(t,x)+Lu(t,x)=f(t,x) ,~~~(t,x)\in\left(0,\infty\right)\times M,\\
    u(0,x)=u_{0}(x),\,\,\, u_{t}(0,x)=u_{1}(x),\,\,\, x\in M,
    \end{array}
    \right.
\end{equation}
where $\lambda$ is a given function and $L$ is a linear differential operator acting in the spatial variable (for example, $L=\Delta_g+a$).

\begin{prop}\label{Prop Duhamel}
The solution to the Cauchy problem \eqref{Equation Duhamel} is given by
\begin{equation}\label{Sol Duhamel}
    u(t,x)= w(t,x) + \int_0^t v(t,x;\tau)\,\d \tau,
\end{equation}
where $w(t,x)$ is the solution to the homogeneous problem
\begin{equation}\label{Homog eqn Duhamel}
    \left\lbrace
    \begin{array}{l}
    w_{tt}(t,x)+\lambda(x)w_{t}(t,x)+Lw(t,x)=0 ,~~~(t,x)\in\left(0,\infty\right)\times M,\\
    w(0,x)=u_{0}(x),\,\,\, w_{t}(0,x)=u_{1}(x),\,\,\, x\in M,
    \end{array}
    \right.
\end{equation}
and $v(t,x;\tau)$ solves the auxiliary Cauchy problem
\begin{equation}\label{Aux eqn Duhamel}
    \left\lbrace
    \begin{array}{l}
    v_{tt}(t,x;\tau)+\lambda(x)v_{t}(t,x;\tau)+Lv(t,x;\tau)=0 ,~~~(t,x)\in\left(\tau,\infty\right)\times M,\\
    v(\tau,x;\tau)=0,\,\,\, v_{t}(\tau,x;\tau)=f(\tau,x),\,\,\, x\in M,
    \end{array}
    \right.
\end{equation}
where $\tau\in\left(0,\infty\right)$ is a parameter.
\end{prop}

\begin{proof}
    Differentiating \eqref{Sol Duhamel} with respect to $t$ and using $v(t,x;t)=0$, we get
    \begin{equation}\label{sol Duhamel u_t}
        \partial_t u(t,x)=\partial_t w(t,x) + \int_0^t \partial_t v(t,x;\tau)\,\d \tau,
    \end{equation}
    and therefore
    \begin{equation}\label{sol Duhamel lambdau_t}
        \lambda(x)\partial_t u(t,x)=\lambda(x)\partial_t w(t,x) + \int_0^t \lambda(x)\partial_t v(t,x;\tau)\,\d \tau.
    \end{equation}
    Differentiating \eqref{sol Duhamel u_t} again and using $\partial_t v(t,x;t) = f(t,x)$, we get
    \begin{equation}\label{sol Duhamel u_tt}
        \partial_{tt} u(t,x)=\partial_{tt} w(t,x) + f(t,x) + \int_0^t \partial_{tt} v(t,x;\tau)\,\d \tau.
    \end{equation}
    Applying $L$ to \eqref{Sol Duhamel} gives
    \begin{equation}\label{sol Duhamel L}
        L u(t,x)=L w(t,x) + \int_0^t L v(t,x;\tau)\,\d \tau.
    \end{equation}
    Adding \eqref{sol Duhamel u_tt}, \eqref{sol Duhamel lambdau_t} and \eqref{sol Duhamel L}, and using that $w$ and $v$ satisfy the equations in \eqref{Homog eqn Duhamel} and \eqref{Aux eqn Duhamel}, we get
    \begin{equation*}
        u_{tt}(t,x)+\lambda(x)u_{t}(t,x)+Lu(t,x)=f(t,x).
    \end{equation*}
    Finally, from \eqref{Sol Duhamel} and \eqref{sol Duhamel u_t}, $u(0,x)=w(0,x)=u_0(x)$ and $u_t(0,x)=\partial_t w(0,x)=u_1(x)$.
\end{proof}

\begin{rem}
    The above statement extends to equations of order $k\in \mathbb{N}$ in time. If
    \begin{equation*}
        \left\lbrace
        \begin{array}{l}        \partial_{t}^{k}u(t,x)+\sum_{j=1}^{k-1}c_{j}(x)\partial_{t}^{j} u(t,x)+Lu(t,x)=f(t,x) ,~~~(t,x)\in\left(0,\infty\right)\times M,\\
        \partial_{t}^{j}u(0,x)=u_{j}(x),\quad j=0,\ldots,k-1, \quad x\in M,
        \end{array}
        \right.
    \end{equation*}
    then $u(t,x)= w(t,x) + \int_0^t v(t,x;\tau)\,\d \tau$, where $w$ solves the homogeneous problem with the same initial data, and $v(\cdot,\cdot;\tau)$ solves the homogeneous equation on $(\tau,\infty)\times M$ with
    \begin{equation*}
    \partial_{t}^{j}v(\tau,x;\tau)=0,\quad j=0,\ldots,k-2,\qquad \partial_{t}^{k-1}v(\tau,x;\tau)=f(\tau,x).
    \end{equation*}
\end{rem}

\subsection{Well-posedness and energy estimates for regular coefficients}
To establish existence and uniqueness of very weak solutions to \eqref{Equation intro}, as well as consistency with the classical solution, we shall repeatedly use the following results, stated under various assumptions on the regularity of $a$ and $b$.

\begin{rem}[Well-posedness]\label{rem:wellposed}
Let $a,b\ge0$ and assume either $a,b\in L^\infty(M)$, or $d>2$ and $a,b\in L^d(M)$. On $\mathcal H=H^1(M)\times L^2(M)$ we use the equivalent inner product
\begin{equation*}
    \bigl\langle(u,v),(\phi,\psi)\bigr\rangle_{\mathcal H}=\int_M\Bigl(g(\nabla_gu,\nabla_g\overline\phi)+(1+a)u\overline\phi+v\overline\psi\Bigr)\d v_g ,
\end{equation*}
whose induced norm is equivalent to the standard norm on $H^1(M)\times L^2(M)$, since $a\geq 0$ gives the lower bound and the second estimate in Corollary \ref{cor:Ld} gives the upper bound when $a\in L^d(M)$ and $d>2$. For
$a\in L^\infty(M)$, the upper bound follows directly from the
boundedness of $a$. Let
\begin{gather*}
    \mathcal A'(u,v)=\bigl(v,\,-\Delta_gu-(1+a)u-bv\bigr),\\ D(\mathcal A')=\{(u,v)\in H^1(M)\times H^1(M):\ \Delta_gu+au+bv\in L^2(M)\}.
\end{gather*}
A direct computation gives $\Re\langle\mathcal A'(u,v),(u,v)\rangle_{\mathcal H}=-\int_Mb|v|^2\,\d v_g\le0$. For $\lambda>0$ and $(\phi,\psi)\in\mathcal H$, the equation $(\lambda-\mathcal A')(u,v)=(\phi,\psi)$ reduces to $v=\lambda u-\phi$ and
\begin{equation*}
    \Delta_gu+(\lambda^2+1+a+\lambda b)u=\psi+(\lambda+b)\phi\in L^2(M),
\end{equation*}
which has a unique solution $u\in H^1(M)$ by the Lax--Milgram theorem, since the associated form is bounded and coercive on $H^1(M)$ by Corollary \ref{cor:Ld}. Hence $\mathcal A'$ is m-dissipative and generates a contraction semigroup (Lumer--Phillips, \cite{Paz83}); $\mathcal A=\mathcal A'+(0,u)$ differs from it by a bounded operator and generates a $C_0$-semigroup. Problem \eqref{Equation intro} is equivalent to $\partial_t(u,u_t)=\mathcal A(u,u_t)$. Consequently, for $(u_0,u_1)\in H^1(M)\times L^2(M)$ there is a unique solution $u\in C([0,T];H^1(M))\cap C^1([0,T];L^2(M))$. Moreover, since $au+bv\in L^2(M)$ for $(u,v)\in H^1\times H^1$, elliptic regularity gives $D(\mathcal A)=H^2(M)\times H^1(M)$, so for $(u_0,u_1)\in H^2(M)\times H^1(M)$ the solution belongs to $C([0,T];H^2(M))\cap C^1([0,T];H^1(M))\cap C^2([0,T];L^2(M))$. The energy identities below are first derived for such data and extend to $H^1\times L^2$ data by density.
\end{rem}

\begin{lem}\label{Lemma1}
    Let $a,b\in L^{\infty}(M)$ be non-negative and suppose that $u_0 \in H^{1}(M)$ and $u_1 \in L^{2}(M)$. Then there is a unique solution $u\in C([0,T];H^{1}(M))\cap C^1([0,T];L^{2}(M))$ of the Cauchy problem \eqref{Equation intro}, and it satisfies the estimate
    \begin{equation}\label{Energy estimate}
         \Vert u(t,\cdot)\Vert_1 \lesssim \Big(1+\Vert a\Vert_{L^{\infty}(M)}\Big)\Big(1+\Vert b\Vert_{L^{\infty}(M)}\Big)\bigg[\Vert u_0\Vert_{H^1(M)} + \Vert u_{1}\Vert_{L^2(M)}\bigg],
    \end{equation}
     for all $t\in [0,T]$.
\end{lem}

\begin{proof}
    Existence and uniqueness follow from Remark \ref{rem:wellposed}. Multiplying the equation in \eqref{Equation intro} by $\overline{u_t}$, integrating over $M$ and taking the real part, we get
    \begin{align} \label{Energy functional}
        \Re\Bigg(\langle u_{tt}(t,\cdot),&u_{t}(t,\cdot)\rangle_{L^2(M)} + \langle \Delta_gu(t,\cdot),u_{t}(t,\cdot)\rangle_{L^2(M)}\\
        & + \langle a(\cdot)u(t,\cdot),u_{t}(t,\cdot)\rangle_{L^2(M)} + \langle b(\cdot)u_{t}(t,\cdot),u_{t}(t,\cdot)\rangle_{L^2(M)}\Bigg) = 0.\nonumber
    \end{align}
    We have
    \begin{equation*}
        \Re\langle u_{tt}(t,\cdot),u_{t}(t,\cdot)\rangle_{L^2(M)} = \frac{1}{2}\partial_{t}\Vert u_{t}(t,\cdot)\Vert_{L^2(M)}^2,
    \end{equation*}
    and, by integration by parts,
    \begin{equation*}
        \Re\langle \Delta_gu(t,\cdot),u_{t}(t,\cdot)\rangle_{L^2(M)} = \frac{1}{2}\partial_{t}\Vert \nabla_gu(t,\cdot)\Vert_{L^2(M)}^2.
    \end{equation*}
    For the remaining terms in \eqref{Energy functional}, we have
    \begin{equation*}
    \begin{gathered}
        \Re\langle a(\cdot)u(t,\cdot),u_{t}(t,\cdot)\rangle_{L^2(M)} = \frac{1}{2}\partial_t\Vert a^{\frac{1}{2}}(\cdot)u(t,\cdot)\Vert_{L^2(M)}^2,\\
        \Re\langle b(\cdot)u_{t}(t,\cdot),u_{t}(t,\cdot)\rangle_{L^2(M)} = \Vert b^{\frac{1}{2}}(\cdot)u_{t}(t,\cdot)\Vert_{L^2(M)}^2.
    \end{gathered}
    \end{equation*}
    Substituting these identities into \eqref{Energy functional} we get
    \begin{equation*}
        \partial_{t}E(t) = -2\Vert b^{\frac{1}{2}}(\cdot)u_{t}(t,\cdot)\Vert_{L^2(M)}^2\le0,
    \end{equation*}
    where
    \begin{equation*}
        E(t):= \Vert u_{t}(t,\cdot)\Vert_{L^2(M)}^2 + \Vert \nabla_gu(t,\cdot)\Vert_{L^2(M)}^2 + \Vert a^{\frac{1}{2}}(\cdot)u(t,\cdot)\Vert_{L^2(M)}^2
    \end{equation*}
    is the energy of the system \eqref{Equation intro}. Hence $E(t)\leq E(0)$ for all $t\in [0,T]$. Since $\Vert a^{\frac{1}{2}}u_{0}\Vert_{L^2(M)}^2 \leq \Vert a\Vert_{L^{\infty}(M)}\Vert u_0\Vert_{L^2(M)}^2$, all terms in $E(t)$ satisfy
    \begin{multline}\label{Energy1}
        \bigg\{\Vert u_{t}(t,\cdot)\Vert_{L^2(M)}^2, \Vert \nabla_gu(t,\cdot)\Vert_{L^2(M)}^2,\Vert a^{\frac{1}{2}}(\cdot)u(t,\cdot)\Vert_{L^2(M)}^2\bigg\}\\ \lesssim \big(1+\Vert a\Vert_{L^{\infty}(M)}\big)\big[\Vert u_0\Vert_{H^1(M)} + \Vert u_{1}\Vert_{L^2(M)}\big]^2,
    \end{multline}
    uniformly in $t\in [0,T]$.

    We now estimate $u$. Applying the spectral Fourier transform to \eqref{Equation intro} we obtain the family of ordinary differential equations
    \begin{equation*}
        \widehat{u}_{tt}(t,j)+\lambda_j\widehat{u}(t,j)=\widehat{f}(t,j), \quad t\in [0,T],\ j=0,1,\cdots,
    \end{equation*}
    with $\widehat{u}(0,j)=\widehat{u}_{0}(j)$ and $\widehat{u}_{t}(0,j)=\widehat{u}_{1}(j)$, where $f(t,x):=-a(x)u(t,x)-b(x)u_{t}(t,x)$. Treating $\widehat{f}(t,j)$ as a source term and using Proposition \ref{Prop Duhamel} with $\lambda \equiv0$, we obtain, for $\lambda_j>0$,
    \begin{equation*}
        \widehat{u}(t,j)=\cos (t\sqrt{\lambda_j}) \widehat{u}_{0}(j) + \frac{\sin (t\sqrt{\lambda_j})}{\sqrt{\lambda_j}} \widehat{u}_{1}(j) + \int_{0}^{t}\frac{\sin ((t-\tau)\sqrt{\lambda_j})}{\sqrt{\lambda_j}} \widehat{f}(\tau,j)\, \d\tau,
    \end{equation*}
    and, for $\lambda_j=0$,
    \begin{equation*}
        \widehat{u}(t,j)=\widehat{u}_0(j) + t\widehat{u}_1(j) + \int_0^t (t-\tau)\widehat{f}(\tau,j)\,\d \tau.
    \end{equation*}
    Since $|\cos(t\sqrt{\lambda_j})|\le1$ and $|\sin(t\sqrt{\lambda_j})|/\sqrt{\lambda_j}\le\min\{t,\lambda_1^{-1/2}\}\le T$ for $\lambda_j>0$ and $t\in[0,T]$, taking the $\ell^2$ norm and using the Cauchy--Schwarz inequality in $\tau$ gives
    \begin{equation*}
        \Vert \widehat{u}(t,\cdot)\Vert_{{\ell^2(\mathbb N_0, \Sigma)}}^{2} \lesssim \Vert \widehat{u}_{0}\Vert_{{\ell^2(\mathbb N_0, \Sigma)}}^{2} + \Vert \widehat{u}_{1}\Vert_{{\ell^2(\mathbb N_0, \Sigma)}}^{2} + \int_{0}^{t}\Vert \widehat{f}(\tau,\cdot)\Vert_{{\ell^2(\mathbb N_0, \Sigma)}}^{2}\,\d \tau,
    \end{equation*}
    and by the Parseval--Plancherel identity,
    \begin{equation}\label{Estimate1 u}
        \Vert u(t,\cdot)\Vert_{L^2(M)}^{2} \lesssim \Vert u_{0}\Vert_{L^2(M)}^{2} + \Vert u_{1}\Vert_{L^2(M)}^{2} + \int_{0}^{t}\Vert f(\tau,\cdot)\Vert_{L^2(M)}^{2}\,\d \tau,
    \end{equation}
    for all $t\in [0,T]$. By \eqref{Energy1},
    \begin{equation*}
        \Vert a u(\tau,\cdot)\Vert_{L^2(M)} \leq \Vert a\Vert_{L^{\infty}(M)}^{\frac{1}{2}} \Vert a^{\frac{1}{2}}u(\tau,\cdot)\Vert_{L^2(M)}
        \lesssim \big(1+\Vert a\Vert_{L^{\infty}(M)}\big)\big[\Vert u_0\Vert_{H^1(M)} + \Vert u_{1}\Vert_{L^2(M)}\big],
    \end{equation*}
    and
    \begin{align*}
        \Vert b u_{t}(\tau,\cdot)\Vert_{L^2(M)} &\leq \Vert b\Vert_{L^{\infty}(M)} \Vert u_{t}(\tau,\cdot)\Vert_{L^2(M)}\\
        &\lesssim \Vert b\Vert_{L^{\infty}(M)}\big(1+\Vert a\Vert_{L^{\infty}(M)}\big)\big[\Vert u_0\Vert_{H^1(M)} + \Vert u_{1}\Vert_{L^2(M)}\big].
    \end{align*}
    Hence
    \begin{equation}\label{Estimate f}
        \Vert f(\tau,\cdot)\Vert_{L^2(M)} \lesssim \big(1+\Vert a\Vert_{L^{\infty}(M)}\big)\big(1+\Vert b\Vert_{L^{\infty}(M)}\big)\big[\Vert u_0\Vert_{H^1(M)} + \Vert u_{1}\Vert_{L^2(M)}\big].
    \end{equation}
    Substituting \eqref{Estimate f} into \eqref{Estimate1 u} and combining with \eqref{Energy1} proves \eqref{Energy estimate}.
\end{proof}

\begin{rem}\label{rem:simpler}
Since $\|u(t)\|_{L^2}\le\|u_0\|_{L^2}+T\sup_{s}\|u_t(s)\|_{L^2}$, estimate \eqref{Energy1} alone already yields $\|u(t,\cdot)\|_1\lesssim(1+\|a\|_{L^\infty})^{1/2}[\|u_0\|_{H^1}+\|u_1\|_{L^2}]$, which is sharper than \eqref{Energy estimate} and does not involve $b$. We keep \eqref{Energy estimate} in the form above, since only its polynomial dependence on the coefficients matters below.
\end{rem}

\begin{lem}\label{Lemma2}
    Let $d>2$ and let $a,b\in L^{d}(M)$ be non-negative.
    \begin{enumerate}
    \item If $u_0\in H^{1}(M)$ and $u_1\in L^{2}(M)$, there is a unique solution $u\in C([0,T]; H^{1}(M))\cap C^{1}([0,T]; L^{2}(M))$ of \eqref{Equation intro}, and
    \begin{equation}\label{Energy estimate Ld}
         \Vert u(t,\cdot)\Vert_1 \lesssim \Big(1+\Vert a\Vert_{L^{d}(M)}\Big)^{\frac12}\bigg[\Vert u_0\Vert_{H^1(M)} + \Vert u_{1}\Vert_{L^2(M)}\bigg],\qquad t\in[0,T].
    \end{equation}
    \item If $u_0\in H^{2}(M)$ and $u_1\in H^{1}(M)$, then $u\in C([0,T]; H^{2}(M))\cap C^{1}([0,T]; H^{1}(M))$ and
    \begin{equation}\label{Energy estimate1}
         \Vert u(t,\cdot)\Vert_2 \lesssim \Big(1+\Vert a\Vert_{L^{d}(M)}\Big)^2\Big(1+\Vert b\Vert_{L^{d}(M)}\Big)^2\bigg[\Vert u_0\Vert_{H^2(M)} + \Vert u_{1}\Vert_{H^1(M)}\bigg],
    \end{equation}
     uniformly in $t\in [0,T]$.
    \end{enumerate}
\end{lem}
\begin{proof}
    Existence, uniqueness and regularity follow from Remark \ref{rem:wellposed}. Proceeding as in the proof of Lemma \ref{Lemma1}, we get
    \begin{equation*}
        \partial_{t}E(t) = -2\Vert b^{\frac{1}{2}}(\cdot)u_{t}(t,\cdot)\Vert_{L^2(M)}^2\leq 0,
    \end{equation*}
    for the energy
    \begin{equation*}
        E(t)= \Vert u_{t}(t,\cdot)\Vert_{L^2(M)}^2 + \Vert \nabla_gu(t,\cdot)\Vert_{L^2(M)}^2 + \Vert a^{\frac{1}{2}}(\cdot)u(t,\cdot)\Vert_{L^2(M)}^2,
    \end{equation*}
    so that
    \begin{equation}\label{Energy decay}
        E(t)\leq \Vert u_{1}\Vert_{L^2(M)}^2 + \Vert \nabla_gu_{0}\Vert_{L^2(M)}^2 + \Vert a^{\frac{1}{2}}(\cdot)u_{0}\Vert_{L^2(M)}^2,
    \end{equation}
    for all $t\in[0,T]$. By Corollary \ref{cor:Ld},
    \begin{equation}\label{Estimate au_0}
        \Vert a^{\frac{1}{2}}u_{0}\Vert_{L^2(M)}^2 \lesssim \Vert a\Vert_{L^d(M)}\Vert u_{0}\Vert_{H^1(M)}^2 .
    \end{equation}
    Substituting \eqref{Estimate au_0} in \eqref{Energy decay}, we get
    \begin{multline}\label{Energy3}
        \bigg\{\Vert u_{t}(t,\cdot)\Vert_{L^2(M)}^2, \Vert \nabla_gu(t,\cdot)\Vert_{L^2(M)}^2, \Vert a^{\frac{1}{2}}(\cdot)u(t,\cdot)\Vert_{L^2(M)}^2\bigg\}\\ \lesssim \big(1+\Vert a\Vert_{L^d(M)}\big)\big[\Vert u_0\Vert_{H^1(M)} + \Vert u_{1}\Vert_{L^2(M)}\big]^2,
    \end{multline}
    uniformly in $t\in [0,T]$. Since $\|u(t)\|_{L^2}\le\|u_0\|_{L^2}+T\sup_s\|u_t(s)\|_{L^2}$, this proves \eqref{Energy estimate Ld}.

    Assume now $u_0\in H^2(M)$, $u_1\in H^1(M)$. By Corollary \ref{cor:Ld} and \eqref{Energy3},
    \begin{multline}\label{Estimate2 au}
        \Vert a u(t,\cdot)\Vert_{L^2(M)} \lesssim \Vert a\Vert_{L^{d}(M)} \Vert u(t,\cdot)\Vert_{H^1(M)}\\\lesssim \Vert a\Vert_{L^{d}(M)} \big(1+\Vert a\Vert_{L^d(M)}\big)\big[\Vert u_0\Vert_{H^1(M)} + \Vert u_{1}\Vert_{L^2(M)}\big],
    \end{multline}
    and
    \begin{equation}\label{Estimate bu_t}
        \Vert b u_t(t,\cdot)\Vert_{L^2(M)} \lesssim \Vert b\Vert_{L^{d}(M)} \left(\Vert u_t(t,\cdot)\Vert_{L^2(M)} + \Vert \nabla_gu_t(t,\cdot)\Vert_{L^2(M)}\right).
    \end{equation}
    To estimate $\nabla_gu_t$, note that $u_t\in C([0,T];H^1(M))\cap C^1([0,T];L^2(M))$ is the solution of
    \begin{equation}\label{Equation in u_t}
        \bigg\lbrace
        \begin{array}{l}
        (u_t)_{tt}(t,x) + \Delta_gu_t(t,x) + a(x)u_t(t,x) + b(x)(u_t)_{t}(t,x)=0, \,\, (t,x)\in [0,T]\times M,\\
        u_t(0,x)=u_{1}(x),\quad u_{tt}(0,x)=-\Delta_gu_0(x) - a(x)u_0(x) - b(x)u_1(x), \quad x\in M,
        \end{array}
    \end{equation}
    as follows from Remark \ref{rem:wellposed}, since the semigroup commutes with its generator. By Corollary \ref{cor:Ld},
    \begin{equation*}
        \Vert u_{tt}(0,\cdot)\Vert_{L^2(M)} \lesssim \Vert u_0\Vert_{H^2(M)}+\Vert a\Vert_{L^{d}(M)} \Vert u_0\Vert_{H^1(M)}+ \Vert b\Vert_{L^{d}(M)} \Vert u_1\Vert_{H^1(M)}.
    \end{equation*}
    Applying \eqref{Energy3} to \eqref{Equation in u_t} gives
    \begin{align}\label{Estimate Delta u_t}
        \Vert \nabla_gu_t(t,\cdot)\Vert_{L^2(M)}+\Vert u_{tt}(t,\cdot)\Vert_{L^2(M)} & \lesssim \big(1+\Vert a\Vert_{L^d(M)}\big)^{\frac{1}{2}}\big[\Vert u_1\Vert_{H^1(M)} + \Vert u_{tt}(0,\cdot)\Vert_{L^2(M)}\big]\nonumber\\
        & \lesssim \big(1+\Vert a\Vert_{L^{d}(M)}\big)^2\big(1+\Vert b\Vert_{L^{d}(M)}\big)\nonumber\\
        &\qquad\times\big[\Vert u_0\Vert_{H^2(M)} + \Vert u_1\Vert_{H^1(M)}\big].
    \end{align}
    Substituting \eqref{Estimate Delta u_t} in \eqref{Estimate bu_t} we get
    \begin{equation}\label{Estimate2 bu_t}
        \Vert b u_t(t,\cdot)\Vert_{L^2(M)} \lesssim \big(1+\Vert a\Vert_{L^{d}(M)}\big)^2\big(1+\Vert b\Vert_{L^{d}(M)}\big)^2\big[\Vert u_0\Vert_{H^2(M)} + \Vert u_1\Vert_{H^1(M)}\big].
    \end{equation}
    Finally, the estimate for $\Vert\Delta_g u\Vert_{L^2(M)}$ follows from the identity
    \begin{equation*}
        \Delta_gu(t,x)=-u_{tt}(t,x) - a(x)u(t,x) - b(x)u_{t}(t,x),
    \end{equation*}
    together with \eqref{Estimate2 au}, \eqref{Estimate Delta u_t} and \eqref{Estimate2 bu_t}. Together with \eqref{Energy estimate Ld} this proves \eqref{Energy estimate1}.
\end{proof}

\section{Very weak well-posedness}
From now on we consider the case when the coefficients $a$, $b$ and the Cauchy data $u_0$ and $u_1$ are irregular, and prove that the Cauchy problem
\begin{equation}\label{Equation sing}
    \bigg\lbrace
    \begin{array}{l}
    u_{tt}(t,x) + \Delta_gu(t,x) + a(x)u(t,x) + b(x)u_{t}(t,x)=0,\\
    u(0,x)=u_{0}(x),\quad u_{t}(0,x)=u_{1}(x),
    \end{array}
\end{equation}
for $(t,x)\in [0,T]\times M$, has a unique very weak solution. We have in mind coefficients with $\delta$- or $\delta^2$-like behaviour. A key ingredient is the regularisation of irregular coefficients and data. In the Euclidean setting this is usually achieved by convolution with a family of Friedrichs mollifiers (see for instance \cite{RST24}), a construction that relies on the translation structure of $\mathbb{R}^d$. Several approaches are possible on a manifold, including regularisation based on the exponential map, regularisation based on the heat kernel, and spectral regularisation associated with the Laplace--Beltrami operator. The chosen regularisation should be compatible with the geometry of the manifold and provide the estimates ensuring moderateness of the regularised nets.

\subsection{Friedrichs-type regularisation based on the exponential map}
\label{subsec:exponential_friedrichs}
Let $(M,g)$ be a compact $d$-dimensional Riemannian manifold without boundary, and let $T_xM$ denote the tangent space at $x\in M$, endowed with the inner product $g_x$ and norm $|\cdot|_g$. We fix
\begin{equation*}
    0<r_0<r<\operatorname{inj}(M),
\end{equation*}
where $\operatorname{inj}(M)$ is the injectivity radius of $M$. Then, for every $x\in M$, the exponential map $\exp_x:B_{T_xM}(0,r)\to B_g(x,r)$ is a diffeomorphism. We denote by $\lambda_x$ the Lebesgue measure on $T_xM$ induced by $g_x$ and by $J_x(\nu)$ the Jacobian of $\exp_x$, defined by
\begin{equation*}
    \exp_x^*(\d v_g)=J_x(\nu)\,\d\lambda_x(\nu),\qquad \nu\in B_{T_xM}(0,r).
\end{equation*}
The function $(x,\nu)\mapsto J_x(\nu)$ is smooth and positive on $\{(x,\nu)\in TM:|\nu|_g\le r\}$, and $J_x(0)=1$. Since this set is compact, there exists $C_0\ge1$ such that
\begin{equation}\label{Jacobian bounds}
    C_0^{-1}\leq J_x(\nu)\leq C_0,\qquad x\in M,\quad |\nu|_g\le r.
\end{equation}
We fix a radial Friedrichs mollifier
\begin{equation*}
     \rho(z)=h(|z|^2),\qquad h\in C^\infty([0,\infty)),\quad h\geq0,
    \quad
    \operatorname{supp}\rho\subset B(0,r_0),\quad \int_{\mathbb{R}^d}\rho(z)\,\d z=1 .
\end{equation*}
For each $x\in M$ we regard $\rho$ as a function on $T_xM$, $\rho_x(\nu):=h(|\nu|^2_g)$; by radiality this does not depend on the choice of an orthonormal basis of $T_xM$. For $\varepsilon\in(0,1]$, we set
\begin{equation*}
    \rho_{x,\varepsilon}(\nu)
    :=
    \varepsilon^{-d}
    \rho_x\left(\frac{\nu}{\varepsilon}\right)
    =
    \varepsilon^{-d}
    h\left(\frac{|\nu|^2_{g}}{\varepsilon^2}\right),
\end{equation*}
so that
\begin{equation*}
    \operatorname{supp}\rho_{x,\varepsilon}
    \subset B_{T_xM}(0,\varepsilon r_0),
    \qquad
    \int_{T_xM}\rho_{x,\varepsilon}(\nu)\,\d\lambda_x(\nu)
    =
    1.
\end{equation*}
For $u\in L^1(M)$, we define its exponential-map-based regularisation by
\begin{equation}\label{exp regularisation}
     u_\varepsilon(x)
    :=
    \int_{T_xM}
    \rho_{x,\varepsilon}(\nu)\,
    u(\exp_x\nu)\,\d\lambda_x(\nu) .
\end{equation}
Using the change of variables $y=\exp_x\nu$, we obtain the kernel representation
\begin{equation}\label{kernel representation}
    u_\varepsilon(x)
    =
    \int_M K_\varepsilon(x,y)u(y)\,\d v_g(y),
    \qquad
    K_\varepsilon(x,y)
    :=
    \begin{cases}
    \displaystyle
    \frac{
        \varepsilon^{-d}h\bigl(d_g(x,y)^2/\varepsilon^2\bigr)
    }{
        J_x\bigl(\exp_x^{-1}(y)\bigr)
    },
    &
    d_g(x,y)<r,
    \\[12pt]
    0,
    &
    \text{otherwise},
    \end{cases}
\end{equation}
where we used $|\exp_x^{-1}(y)|_g=d_g(x,y)$. Since $d_g^2$ and $(x,y)\mapsto J_x(\exp_x^{-1}y)$ are smooth on $\{d_g(x,y)<\operatorname{inj}(M)\}$, and $h(d_g^2/\varepsilon^2)$ vanishes for $d_g\ge\varepsilon r_0$, the kernel satisfies
\begin{equation}\label{kernel properties}
    K_\varepsilon\in C^\infty(M\times M),\qquad K_\varepsilon\ge0,\qquad \int_MK_\varepsilon(x,y)\,\d v_g(y)=1\quad (x\in M),
\end{equation}
and $K_\varepsilon(x,y)=0$ if $d_g(x,y)\ge\varepsilon r_0$. Moreover, in local coordinates, for all multi-indices $\alpha,\beta$,
\begin{equation}\label{kernel derivatives}
    \bigl|\partial_x^\alpha\partial_y^\beta K_\varepsilon(x,y)\bigr|\le C_{\alpha\beta}\,\varepsilon^{-d-|\alpha|-|\beta|},
\end{equation}
because each derivative of $h(d_g^2/\varepsilon^2)$ produces a factor $\varepsilon^{-2}\partial d_g^2=O(\varepsilon^{-1})$ or $\varepsilon^{-2}\partial^2d_g^2=O(\varepsilon^{-2})$ on the support, where $d_g=O(\varepsilon)$. For a distribution $T\in\mathcal D'(M)$, acting on test functions through $\d v_g$, we define accordingly
\begin{equation}\label{regularisation by convolution}
    T_\varepsilon(x)
    :=
    \bigl\langle T,K_\varepsilon(x,\cdot)\bigr\rangle,\qquad x\in M,
\end{equation}
which coincides with \eqref{kernel representation} when $T\in L^1(M)$ and is smooth (see Proposition \ref{prop:exp properties}).

\begin{exam} An example of a radial Friedrichs mollifier is
\begin{equation*}
    \rho(z)=\left\lbrace
    \begin{array}{ll}
    \alpha \,\e^{-\frac{r_0^2}{r_0^2-\vert z\vert^2}} &\vert z\vert <r_0,\\
    0 &\vert z\vert \geq r_0,
    \end{array}
    \right.
\end{equation*}
where the constant $\alpha$ is chosen so that $\int_{\mathbb{R}^d}\rho(z)\,\d z=1$. Here $h(s)=\alpha\,\e^{-r_0^2/(r_0^2-s)}$ for $s<r_0^2$ and $h(s)=0$ otherwise.
\end{exam}

\begin{rem}\label{Remark approx vs regularis}
    The term ``regularisation'' of a function or distribution $f$ will refer to the net of smooth functions $(f_{\varepsilon})_{\varepsilon\in (0,1]}$ obtained through the exponential-map-based regularisation introduced above. In contrast, the term ``approximation'' is used in a more general sense, as an approximating net need not arise from an exponential-map-based regularisation. For example, if $(f_\varepsilon)_{\varepsilon\in(0,1]}$ is a regularisation of $f$, then
\begin{equation*}
    \widetilde{f}_\varepsilon
    = f_\varepsilon + \big(\log(\e/\varepsilon)\big)^{-1}
\end{equation*}
is an approximation of $f$ which does not arise from the exponential-map-based regularisation.
\end{rem}

\begin{defn}[Moderateness]\label{Defn moderateness}
Let $X$ be a normed space of functions on $M$ endowed with the norm $\Vert \cdot\Vert_X$.
\begin{enumerate}
    \item[1.] A net $(f_\varepsilon)_{\varepsilon\in(0,1]}$ from $X$ is said to be $X$-moderate if there exists $N\in\mathbb{N}_0$ such that
\begin{equation*}
    \Vert f_\varepsilon\Vert_X \lesssim \varepsilon^{-N}.
\end{equation*}
    \item[2.] A net $(u_\varepsilon)_{\varepsilon\in(0,1]}$ from $C\big([0,T];H^{1}(M)\big)\cap C^1\big([0,T]; L^{2}(M)\big)$ is said to be $C_1$-moderate if there exists $N\in\mathbb{N}_0$ such that
    \begin{equation*}
        \sup_{t\in [0,T]}\Vert u_\varepsilon(t,\cdot)\Vert_1 \lesssim \varepsilon^{-N}.
    \end{equation*}
    \item[3.] A net $(u_\varepsilon)_{\varepsilon\in(0,1]}$ from $C\big([0,T];H^{2}(M)\big)\cap C^1\big([0,T];H^{1}(M)\big)$ is said to be $C_2$-moderate if there exists $N\in\mathbb{N}_0$ such that
    \begin{equation*}
        \sup_{t\in [0,T]}\Vert u_\varepsilon(t,\cdot)\Vert_2 \lesssim \varepsilon^{-N}.
    \end{equation*}
\end{enumerate}
\end{defn}

\begin{exam}
\label{ex:dirac_moderateness}
Let $x_0\in M$ and let $\delta_{x_0}\in\mathcal{D}'(M)$ be the Dirac distribution, $\langle\delta_{x_0},\phi\rangle=\phi(x_0)$. By \eqref{regularisation by convolution},
\begin{equation*}
     \delta_{x_0,\varepsilon}(x) = K_\varepsilon(x,x_0)
    =\frac{
        \varepsilon^{-d}h\bigl(d_g(x,x_0)^2/\varepsilon^2\bigr)
    }{
        J_x\bigl(\exp_x^{-1}(x_0)\bigr)
    }.
\end{equation*}
By \eqref{Jacobian bounds}, $0\le\delta_{x_0,\varepsilon}\le C_0\|h\|_{L^\infty}\varepsilon^{-d}$, and $\delta_{x_0,\varepsilon}$ is supported in $B_g(x_0,\varepsilon r_0)$, whose volume is at most $C\varepsilon^{d}$. Hence
\begin{equation*}
     \|\delta_{x_0,\varepsilon}\|_{L^\infty(M)}
    \leq
    C\varepsilon^{-d},\qquad
    \| \delta_{x_0,\varepsilon} \|_{L^p(M)} \le C\varepsilon^{-d(1-\frac1p)},\quad 1\le p<\infty .
\end{equation*}
Thus $(\delta_{x_0,\varepsilon})_{\varepsilon}$ is $L^p(M)$-moderate for all $1\le p\le\infty$. Now let $n\in\mathbb{N}$. Although the power $\delta_{x_0}^n$ is not defined in the classical theory of distributions, we may consider the $n$-th power of the regularisation, $\delta_{x_0,\varepsilon}^{n}(x)=\bigl(\delta_{x_0,\varepsilon}(x)\bigr)^n$. The same argument gives
\begin{equation*}
    \|\delta_{x_0,\varepsilon}^{\,n}\|_{L^\infty(M)}
    \leq
    C\varepsilon^{-dn},\qquad
    \| \delta_{x_0,\varepsilon}^{\,n} \|_{L^p(M)} \le C\varepsilon^{-d(n-\frac1p)},\quad1\le p<\infty,
\end{equation*}
so that $\bigl(\delta_{x_0,\varepsilon}^{\,n}\bigr)_{\varepsilon}$ is $L^p(M)$-moderate for every fixed $n\in\mathbb{N}$.
\end{exam}

The following proposition states that moderateness is also a natural assumption for Lebesgue functions.

\begin{prop}
\label{prop:Lp-moderateness}
Let $1\leq p\leq\infty$, $f\in L^p(M)$, and let $(f_\varepsilon)_{\varepsilon\in(0,1]}$ be its regularisation. Then there exists a constant $C>0$, independent of $\varepsilon$, such that
\begin{equation*}
    \|f_\varepsilon\|_{L^p(M)}
    \leq C\|f\|_{L^p(M)}.
\end{equation*}
For $p=\infty$ one can take $C=1$. In particular, $(f_\varepsilon)_\varepsilon$ is $L^p(M)$-moderate.
\end{prop}

\begin{proof}
By \eqref{kernel properties},
\begin{equation}
\label{eq:first-kernel-bound}
    \sup_{x\in M}
    \int_M K_\varepsilon(x,y)\,\d v_g(y)
    =1 .
\end{equation}
On the other hand, $K_\varepsilon(x,y)=\varepsilon^{-d}h(d_g(x,y)^2/\varepsilon^2)/J_x(\exp_x^{-1}y)$ and $d_g(x,y)=|\exp_y^{-1}(x)|_g$. For fixed $y$, the change of variables $x=\exp_y(\nu)$, $\d v_g(x)=J_y(\nu)\,\d\lambda_y(\nu)$, and \eqref{Jacobian bounds} give
\begin{align}
\label{eq:second-kernel-bound}
    \int_M K_\varepsilon(x,y)\,\d v_g(x) & = \int_{B_{T_yM}(0,\varepsilon r_0)}
    \frac{\rho_{y,\varepsilon}(\nu)\,J_y(\nu)}{J_{\exp_y\nu}\bigl(\exp_{\exp_y\nu}^{-1}(y)\bigr)}
    \,\d\lambda_y(\nu)\nonumber\\
    &\leq C_0^2 \int_{T_yM}\rho_{y,\varepsilon}(\nu)\,\d\lambda_y(\nu)=C_0^2,
\end{align}
uniformly in $y\in M$. For $1\leq p <\infty$, the Schur test, together with \eqref{eq:first-kernel-bound} and \eqref{eq:second-kernel-bound}, yields $\|f_\varepsilon\|_{L^p(M)}\leq C_0^{2/p}\|f\|_{L^p(M)}$. For $p=\infty$, \eqref{eq:first-kernel-bound} and $K_\varepsilon\ge0$ give $|f_\varepsilon(x)|\le\|f\|_{L^\infty(M)}$ for every $x\in M$.
\end{proof}

The regularisation has the approximation properties required in the theory.

\begin{prop}\label{prop:exp properties}
For $f\in L^1(M)$ and $T\in\mathcal D'(M)$, let $f_\varepsilon$
and $T_\varepsilon$ denote their exponential-map-based regularisations.
For every $\varepsilon\in(0,1]$, both $f_\varepsilon$ and
$T_\varepsilon$ belong to $C^\infty(M)$. Moreover, the following
properties hold.
\begin{enumerate}
    \item If $f\geq 0$ almost everywhere on $M$, then
$f_\varepsilon(x)\geq 0$ for every $x\in M$. Furthermore, if $T$
is a non-negative distribution, then $T_\varepsilon(x)\geq 0$
for every $x\in M$.
    \item If $f\in C(M)$, then $f_\varepsilon\to f$ uniformly on $M$; if $f\in L^p(M)$, $1\le p<\infty$, then $f_\varepsilon\to f$ in $L^p(M)$.
    \item Let $k\in\mathbb N$ and $f\in H^k(M)$. There exists a
constant $C>0$, independent of $f$ and $\varepsilon$, such that $\|f_\varepsilon\|_{H^k(M)}
    \leq C\|f\|_{H^k(M)}$ for all $\varepsilon\in(0,1]$. Moreover, $f_\varepsilon\to f$ in $H^k(M)$ as $\varepsilon\to0$.
    \item If $T\in\mathcal D'(M)$, then $T_\varepsilon\to T$ in $\mathcal D'(M)$.
    \item If $T\in H^{-s}(M)$ for some $s\in\mathbb N_0$, then for every $k\in\mathbb N_0$,
    \begin{equation*}
        \|T_\varepsilon\|_{C^k(M)}\le C_k\,\varepsilon^{-\frac d2-s-k}\|T\|_{H^{-s}(M)} .
    \end{equation*}
    In particular, the regularisation of any distribution is $L^p(M)$-, $H^k(M)$- and $C^k(M)$-moderate for all $1\le p\le\infty$ and $k\in\mathbb N_0$.
\end{enumerate}
\end{prop}

\begin{proof}
Fix $\varepsilon\in(0,1]$. Since $M$ is compact, $T\in H^{-s}(M)$ for some $s\in\mathbb N_0$, and therefore
\begin{equation*}
    |\langle T,\psi\rangle|\le\|T\|_{H^{-s}(M)}\|\psi\|_{H^s(M)}\le C\|T\|_{H^{-s}(M)}\|\psi\|_{C^s(M)},\qquad \psi\in C^\infty(M),
\end{equation*}
where $\|\cdot\|_{C^s(M)}$ is defined through a fixed finite atlas and $C$ depends only on $(M,g)$, $s$ and this atlas. Let $(U,\varphi)$ be a chart and let $x\in U$. For
$j\in\{1,\ldots,d\}$, let $e_j$ denote the $j$-th standard basis
vector of $\mathbb{R}^d$, and for sufficiently small $|t|$, let us write
$x+te_j:=\varphi^{-1}(\varphi(x)+te_j)$. Let $\alpha$ be a multi-index. Since $K_\varepsilon\in C^\infty(M\times M)$, Taylor's formula in $x^j$ gives
\begin{equation*}
    \bigl\|\partial_x^\alpha K_\varepsilon(x+te_j,\cdot)-\partial_x^\alpha K_\varepsilon(x,\cdot)-t\,\partial_{x^j}\partial_x^\alpha K_\varepsilon(x,\cdot)\bigr\|_{C^s(M)}\le C\,t^2,
\end{equation*}
where $C$ is independent of $t$. Applying $T$, we see that $x\mapsto\langle T,\partial_x^\alpha K_\varepsilon(x,\cdot)\rangle$ has the partial derivative with respect to $x^j$ equal to $\langle T,\partial_{x^j}\partial_x^\alpha K_\varepsilon(x,\cdot)\rangle$. Moreover, every point of $U$ has a compact neighbourhood $Q\subset U$ with $\varphi(Q)$ convex. By the mean value theorem, for $x,x'\in Q$,
\begin{equation*}
    \bigl\|\partial_x^\alpha K_\varepsilon(x',\cdot)-\partial_x^\alpha K_\varepsilon(x,\cdot)\bigr\|_{C^s(M)}\le C\,|\varphi(x')-\varphi(x)|,
\end{equation*}
for a constant $C$ depending on $Q$. Hence $x\mapsto\langle T,\partial_x^\alpha K_\varepsilon(x,\cdot)\rangle$ is Lipschitz on $Q$, and therefore continuous on $U$. Starting from $\alpha=0$ and arguing by induction on $|\alpha|$, we obtain
\begin{equation}\label{eq:derivative of T_eps}
    \partial^\alpha T_\varepsilon(x)=\bigl\langle T,\partial_x^\alpha K_\varepsilon(x,\cdot)\bigr\rangle,\qquad x\in U,
\end{equation}
and each $\partial^\alpha T_\varepsilon$ is continuous on $U$. Hence $T_\varepsilon\in C^\infty(M)$. Finally, for $f\in L^1(M)$, applying the preceding argument to the distribution induced by $f$ gives $f_\varepsilon\in C^\infty(M)$.

(1) For every $x\in M$, the function $K_\varepsilon(x,\cdot)$
is a non-negative test function. Hence, if $T\geq 0$, then
$T_\varepsilon(x)=\langle T,K_\varepsilon(x,\cdot)\rangle\geq 0$.
The same conclusion holds for $f_\varepsilon$ whenever $f\geq 0$
almost everywhere, since such an $f$ induces a non-negative
distribution.

(2) For $f\in C(M)$, by \eqref{kernel properties},
\begin{equation*}
    |f_\varepsilon(x)-f(x)|\le\int_MK_\varepsilon(x,y)|f(y)-f(x)|\,\d v_g(y)\le\sup_{d_g(x,y)\le\varepsilon r_0}|f(y)-f(x)|,
\end{equation*}
which tends to zero uniformly in $x$ by uniform continuity of $f$. For $f\in L^p(M)$, $p<\infty$, the claim follows from the density of $C(M)$ in $L^p(M)$ and the uniform bound of Proposition \ref{prop:Lp-moderateness}.

(3) Cover $M$ by finitely many open sets $U_i$ carrying smooth orthonormal frames $E^i=(E^i_1,\ldots,E^i_d)$, and let $\{\kappa_i\}$ be a subordinate smooth partition of unity. For $x\in U_i$ and $w\in\mathbb R^d$ put $\Phi^i(x,w)=\exp_x\bigl(w^lE^i_l(x)\bigr)$. Since $\rho$ is radial, \eqref{exp regularisation} can be written as
\begin{equation*}
    f_\varepsilon(x)=\int_{\mathbb R^d}\rho(z)\,f\bigl(\Phi^i(x,\varepsilon z)\bigr)\,\d z,\qquad x\in U_i .
\end{equation*}
The map $\Phi^i$ is smooth and $\Phi^i(\cdot,0)=\mathrm{id}$. By compactness, there is $r_1>0$ such that for $|w|\le r_1$ the map $x\mapsto\Phi^i(x,w)$ is a diffeomorphism from a neighbourhood of $\operatorname{supp}\kappa_i$ onto its image, with derivatives up to order $k$ and inverse Jacobian bounded uniformly in $|w|\le r_1$. Hence $\|\kappa_i\,(f\circ\Phi^i(\cdot,w))\|_{H^k(M)}\le C\|f\|_{H^k(M)}$ uniformly in $|w|\le r_1$. Set $\varepsilon_0=\min\{1,r_1/r_0\}$. For
$0<\varepsilon\leq\varepsilon_0$ and $z\in\operatorname{supp}\rho$,
we have $|\varepsilon z|\leq r_1$. Minkowski's integral inequality
therefore gives
\begin{equation*}
    \|\kappa_if_\varepsilon\|_{H^k(M)}\le\int_{\mathbb R^d}\rho(z)\,\bigl\|\kappa_i\,\bigl(f\circ\Phi^i(\cdot,\varepsilon z)\bigr)\bigr\|_{H^k(M)}\,\d z\le C\|f\|_{H^k(M)},
\end{equation*}
first for smooth $f$ and then by density, and summing over $i$ gives the bound. For $\varepsilon_0\leq\varepsilon\leq1$, the kernel derivative
bounds in \eqref{kernel derivatives} are uniform in $\varepsilon$. Hence
\begin{equation*}
    \|f_\varepsilon\|_{H^k(M)}
    \leq C\|f\|_{L^1(M)}
    \leq C'\|f\|_{H^k(M)}.
\end{equation*} 
For $f\in C^\infty(M)$, we have that $f_\varepsilon(x)-f(x)=\int\rho(z)\bigl[f(\Phi^i(x,\varepsilon z))-f(\Phi^i(x,0))\bigr]\d z$, and all $x$-derivatives of the bracket are $O(\varepsilon)$ uniformly, so $f_\varepsilon\to f$ in $C^k(M)$. Convergence in $H^k(M)$ for general $f$ follows by density and the uniform bound.

(4) For $\phi\in C^\infty(M)$, the map $x\mapsto K_\varepsilon(x,\cdot)\phi(x)$ is continuous from $M$ into $C^s(M)$, as shown above, and $T$ extends continuously to $C^s(M)$. Hence $\langle T_\varepsilon,\phi\rangle=\langle T,K_\varepsilon^t\phi\rangle$ with $K^t_\varepsilon\phi(y)=\int_MK_\varepsilon(x,y)\phi(x)\,\d v_g(x)$. As in \eqref{eq:second-kernel-bound} and in the proof of (3),
\begin{equation*}
    K^t_\varepsilon\phi(y)=\int_{\mathbb R^d}\rho(z)\,\Psi^i(y,\varepsilon z)\,\d z,\qquad
    \Psi^i(y,w)=\frac{\phi\bigl(\Phi^i(y,w)\bigr)\,J_y\bigl(w^lE^i_l(y)\bigr)}{J_{\Phi^i(y,w)}\bigl(\exp^{-1}_{\Phi^i(y,w)}(y)\bigr)},
\end{equation*}
for $y\in U_i$. The function $\Psi^i$ is smooth with $\Psi^i(y,0)=\phi(y)$, because $J_y(0)=1$. Hence $K^t_\varepsilon\phi\to\phi$ in $C^\infty(M)$, and $\langle T_\varepsilon,\phi\rangle\to\langle T,\phi\rangle$.

(5) For $x\in M$ and a multi-index $\alpha$ (in local coordinates), \eqref{eq:derivative of T_eps} gives $|\partial^\alpha T_\varepsilon(x)|\le\|T\|_{H^{-s}}\|\partial_x^\alpha K_\varepsilon(x,\cdot)\|_{H^s}$. By \eqref{kernel derivatives} and since $K_\varepsilon(x,\cdot)$ is supported in $B_g(x,\varepsilon r_0)$, whose volume is $O(\varepsilon^d)$, we have $\|\partial_x^\alpha K_\varepsilon(x,\cdot)\|_{H^s}\le C\varepsilon^{-d-|\alpha|-s}\varepsilon^{d/2}$. This proves the estimate, and moderateness in $L^p$ and $H^k$ follows from $\|\cdot\|_{L^p}+\|\cdot\|_{H^k}\lesssim\|\cdot\|_{C^k}$.
\end{proof}

\begin{rem}\label{rem:r0}
By Example \ref{ex:dirac_moderateness} and Proposition \ref{prop:exp properties}, the exponential-map-based regularisations of arbitrary distributions, of $\delta_{x_0}$ and of its powers satisfy all moderateness requirements in the definitions below, and non-negative distributions have non-negative regularisations.
\end{rem}

\subsection{Existence of very weak solutions}
We now introduce the notion of very weak solution. To this end, we regularise the irregular coefficients and initial data, which associates with the original problem a family of regularised problems with smooth coefficients and data.

\begin{defn}[Very weak solution]\label{Defn1 V.W.S}
    A net $(u_{\varepsilon})_{\varepsilon}\subset C([0,T];H^{1}(M))\cap C^1([0,T];L^{2}(M))$ is said to be a very weak solution of type $1$ to the Cauchy problem \eqref{Equation sing} if there exist
    \begin{itemize}
        \item $L^{\infty}(M)$-moderate approximations $(a_{\varepsilon})_{\varepsilon}$ and $(b_{\varepsilon})_{\varepsilon}$ of $a$ and $b$, with $a_{\varepsilon} \geq 0$ and $b_{\varepsilon} \geq 0$,
        \item an $H^{1}(M)$-moderate approximation $(u_{0,\varepsilon})_{\varepsilon}$ of $u_0$,
        \item an $L^{2}(M)$-moderate approximation $(u_{1,\varepsilon})_{\varepsilon}$ of $u_1$,
    \end{itemize}
    such that $(u_{\varepsilon})_{\varepsilon}$ solves the approximating problems
    \begin{equation}\label{Approximating equation}
        \bigg\{
        \begin{array}{l}
        \partial_{t}^2u_{\varepsilon}(t,x) + \Delta_gu_{\varepsilon}(t,x) + a_{\varepsilon}(x)u_{\varepsilon}(t,x) + b_{\varepsilon}(x)\partial_{t}u_{\varepsilon}(t,x)=0, \,\, (t,x)\in [0,T]\times M,\\
        u_{\varepsilon}(0,x)=u_{0,\varepsilon}(x),\quad \partial_{t}u_{\varepsilon}(0,x)=u_{1,\varepsilon}(x), \quad x\in M,
        \end{array}
    \end{equation}
    for all $\varepsilon\in (0,1]$, and is $C_1$-moderate.
\end{defn}

We also have the following alternative definition, under the assumptions of Lemma \ref{Lemma2}.

\begin{defn}\label{Defn2 V.W.S}
    Let $d>2$. A net $(u_{\varepsilon})_{\varepsilon}\subset C([0,T];H^{2}(M))\cap C^1([0,T];H^{1}(M))$ is said to be a very weak solution of type $2$ to the Cauchy problem \eqref{Equation sing} if there exist
    \begin{itemize}
        \item $L^{d}(M)$-moderate approximations $(a_{\varepsilon})_{\varepsilon}$ and $(b_{\varepsilon})_{\varepsilon}$ of $a$ and $b$, with $a_{\varepsilon} \geq 0$ and $b_{\varepsilon} \geq 0$,
        \item an $H^{2}(M)$-moderate approximation $(u_{0,\varepsilon})_{\varepsilon}$ of $u_0$,
        \item an $H^{1}(M)$-moderate approximation $(u_{1,\varepsilon})_{\varepsilon}$ of $u_1$,
    \end{itemize}
    such that $(u_{\varepsilon})_{\varepsilon}$ solves the approximating problems \eqref{Approximating equation} for all $\varepsilon\in (0,1]$, and is $C_2$-moderate.
\end{defn}
In both definitions the approximations are taken smooth, as is the case for the exponential-map-based regularisations (Remark \ref{rem:r0}). Under these assumptions, the existence of a very weak solution is straightforward.

\begin{thm}\label{Thm1 existence}
    Assume that there exist $L^{\infty}(M)$-, $L^{\infty}(M)$-, $H^{1}(M)$- and $L^2(M)$-moderate approximations of $a,b,u_0$ and $u_1$, respectively, with $a_{\varepsilon} \geq 0$ and $b_{\varepsilon} \geq 0$. Then the Cauchy problem \eqref{Equation sing} has a very weak solution of type $1$.
\end{thm}

\begin{proof}
    By assumption, there exist $N_1,N_2,N_3,N_4 \in \mathbb{N}_0$ such that
    \begin{equation*}
        \Vert a_{\varepsilon}\Vert_{L^{\infty}(M)} \lesssim \varepsilon^{-N_1},\quad \Vert b_{\varepsilon}\Vert_{L^{\infty}(M)} \lesssim \varepsilon^{-N_2},\quad
        \Vert u_{0,\varepsilon}\Vert_{H^1(M)} \lesssim \varepsilon^{-N_3},\quad \Vert u_{1,\varepsilon}\Vert_{L^2(M)} \lesssim \varepsilon^{-N_4}.
    \end{equation*}
    By Lemma \ref{Lemma1}, for each $\varepsilon$ the approximating problem \eqref{Approximating equation} has a unique solution $u_\varepsilon\in C([0,T];H^1(M))\cap C^1([0,T];L^2(M))$, and by \eqref{Energy estimate},
    \begin{equation*}
        \Vert u_{\varepsilon}(t,\cdot)\Vert_1 \lesssim \varepsilon^{-N_1-N_2-\max \{N_3,N_4\}},
    \end{equation*}
    uniformly in $t\in [0,T]$. Hence $(u_{\varepsilon})_{\varepsilon}$ is $C_1$-moderate.
\end{proof}

In the case $d>2$, under the hypotheses of Definition \ref{Defn2 V.W.S}, we have the following analogue, whose proof is identical, using \eqref{Energy estimate1} instead of \eqref{Energy estimate}.

\begin{thm}\label{Thm2 existence}
    Let $d>2$. Assume that there exist $L^{d}(M)$-, $L^{d}(M)$-, $H^{2}(M)$- and $H^{1}(M)$-moderate approximations of $a,b,u_0$ and $u_1$, respectively, with $a_{\varepsilon} \geq 0$ and $b_{\varepsilon} \geq 0$. Then the Cauchy problem \eqref{Equation sing} has a very weak solution of type $2$.
\end{thm}

\subsection{Uniqueness}
We now establish uniqueness of the very weak solution to \eqref{Equation sing} in both settings, namely under the assumptions of Theorem \ref{Thm1 existence} and under those of Theorem \ref{Thm2 existence}.

\begin{defn}[Negligibility]\label{Defn negligibility}
    Let $X$ be a normed space endowed with the norm $\Vert\cdot\Vert_X$. A net $(f_\varepsilon)_{\varepsilon\in(0,1]}$ from $X$ is said to be $X$-negligible if, for every $k>0$, there is $C_k$ such that
    \begin{equation*}
        \Vert f_\varepsilon\Vert_X \le C_k\varepsilon^k\qquad\text{for all sufficiently small }\varepsilon.
    \end{equation*}
\end{defn}
Roughly speaking, uniqueness of a very weak solution means that very weak solutions are stable under negligible changes in the approximations of the coefficients and data.
\begin{defn}[Uniqueness]\label{Defn1 uniqueness}
    We say that the Cauchy problem \eqref{Equation sing} has a unique very weak solution of type $1$ if, for all families of approximations $(a_{\varepsilon})_{\varepsilon}$, $(\Tilde{a}_{\varepsilon})_{\varepsilon}$, $(b_{\varepsilon})_{\varepsilon}$, $(\Tilde{b}_{\varepsilon})_{\varepsilon}$, $(u_{0,\varepsilon})_{\varepsilon}$, $(\Tilde{u}_{0,\varepsilon})_{\varepsilon}$, $(u_{1,\varepsilon})_{\varepsilon}$, $(\Tilde{u}_{1,\varepsilon})_{\varepsilon}$ as in Definition \ref{Defn1 V.W.S}, such that the nets $(a_{\varepsilon}-\Tilde{a}_{\varepsilon})_{\varepsilon}$, $(b_{\varepsilon}-\Tilde{b}_{\varepsilon})_{\varepsilon}$, $(u_{0,\varepsilon}-\Tilde{u}_{0,\varepsilon})_{\varepsilon}$ and $(u_{1,\varepsilon}-\Tilde{u}_{1,\varepsilon})_{\varepsilon}$ are, respectively, $L^{\infty}(M)$-, $L^{\infty}(M)$-, $H^{1}(M)$- and $L^2(M)$-negligible, it follows that the net
    \begin{equation*}
        \big(u_{\varepsilon}(t,\cdot)-\Tilde{u}_{\varepsilon}(t,\cdot)\big)_{\varepsilon}
    \end{equation*}
    is $L^2(M)$-negligible uniformly in $t\in [0,T]$, where $(u_{\varepsilon})_{\varepsilon}$ and $(\Tilde{u}_{\varepsilon})_{\varepsilon}$ are the solutions of the approximating Cauchy problems
    \begin{equation}\label{Approximating equation for u}
        \bigg\{
        \begin{array}{l}
        \partial_{t}^2u_{\varepsilon}(t,x) + \Delta_gu_{\varepsilon}(t,x) + a_{\varepsilon}(x)u_{\varepsilon}(t,x) + b_{\varepsilon}(x)\partial_{t}u_{\varepsilon}(t,x)=0, \,\, (t,x)\in [0,T]\times M,\\
        u_{\varepsilon}(0,x)=u_{0,\varepsilon}(x),\quad \partial_{t}u_{\varepsilon}(0,x)=u_{1,\varepsilon}(x), \quad x\in M,
        \end{array}
    \end{equation}
    and
    \begin{equation}\label{Approximating equation for u tilde}
        \bigg\{
        \begin{array}{l}
        \partial_{t}^2\Tilde{u}_{\varepsilon}(t,x) + \Delta_g\Tilde{u}_{\varepsilon}(t,x) + \Tilde{a}_{\varepsilon}(x)\Tilde{u}_{\varepsilon}(t,x) + \Tilde{b}_{\varepsilon}(x)\partial_{t}\Tilde{u}_{\varepsilon}(t,x)=0, \,\, (t,x)\in [0,T]\times M,\\
        \Tilde{u}_{\varepsilon}(0,x)=\Tilde{u}_{0,\varepsilon}(x),\quad \partial_{t}\Tilde{u}_{\varepsilon}(0,x)=\Tilde{u}_{1,\varepsilon}(x), \quad x\in M,
        \end{array}
    \end{equation}
    respectively.
\end{defn}

\begin{thm}\label{Thm1 uniqueness}
    Assume that $a,b \geq 0$, in the sense that their approximating nets are non-negative. Under the conditions of Theorem \ref{Thm1 existence}, the very weak solution to the Cauchy problem \eqref{Equation sing} is unique.
\end{thm}

\begin{proof}
    Let $(u_{\varepsilon})_{\varepsilon}$ and $(\Tilde{u}_{\varepsilon})_{\varepsilon}$ solve \eqref{Approximating equation for u} and \eqref{Approximating equation for u tilde}, where the differences of coefficients and data are negligible as in Definition \ref{Defn1 uniqueness}. The function $U_{\varepsilon}:=u_{\varepsilon}-\Tilde{u}_{\varepsilon}$ satisfies
    \begin{equation*}
        \bigg\{
        \begin{array}{l}
        \partial_{t}^2U_{\varepsilon}(t,x) + \Delta_gU_{\varepsilon}(t,x) + a_{\varepsilon}(x)U_{\varepsilon}(t,x) + b_{\varepsilon}(x)\partial_{t}U_{\varepsilon}(t,x)=f_{\varepsilon}(t,x),\\
        U_{\varepsilon}(0,x)=(u_{0,\varepsilon}-\Tilde{u}_{0,\varepsilon})(x),\quad \partial_{t}U_{\varepsilon}(0,x)=(u_{1,\varepsilon}-\Tilde{u}_{1,\varepsilon})(x),
        \end{array}
    \end{equation*}
    for $(t,x)\in [0,T]\times M$, where
    \begin{equation*}
        f_{\varepsilon}(t,x):=\big(\Tilde{a}_{\varepsilon}(x)-a_{\varepsilon}(x)\big)\Tilde{u}_{\varepsilon}(t,x) + \big(\Tilde{b}_{\varepsilon}(x)-b_{\varepsilon}(x)\big)\partial_{t}\Tilde{u}_{\varepsilon}(t,x).
    \end{equation*}
    By Duhamel's principle (Proposition \ref{Prop Duhamel}),
    \begin{equation}\label{Duhamel1 solution}
        U_{\varepsilon}(t,x) = W_{\varepsilon}(t,x) + \int_{0}^{t}V_{\varepsilon}(t,x;\tau)\,\d \tau,
    \end{equation}
    where $W_{\varepsilon}$ solves the homogeneous problem
    \begin{equation}\label{Equation1 W}
        \bigg\{
        \begin{array}{l}
        \partial_{t}^2W_{\varepsilon}(t,x) + \Delta_gW_{\varepsilon}(t,x) + a_{\varepsilon}(x)W_{\varepsilon}(t,x) + b_{\varepsilon}(x)\partial_{t}W_{\varepsilon}(t,x)=0,\\
        W_{\varepsilon}(0,x)=(u_{0,\varepsilon}-\Tilde{u}_{0,\varepsilon})(x),\quad \partial_{t}W_{\varepsilon}(0,x)=(u_{1,\varepsilon}-\Tilde{u}_{1,\varepsilon})(x),
        \end{array}
    \end{equation}
    for $(t,x)\in [0,T]\times M$, and $V_{\varepsilon}(t,x;\tau)$ solves
    \begin{equation}\label{Equation1 V}
        \bigg\{
        \begin{array}{l}
        \partial_{t}^2V_{\varepsilon}(t,x;\tau) + \Delta_gV_{\varepsilon}(t,x;\tau) + a_{\varepsilon}(x)V_{\varepsilon}(t,x;\tau) + b_{\varepsilon}(x)\partial_{t}V_{\varepsilon}(t,x;\tau)=0,\\
        V_{\varepsilon}(\tau,x;\tau)=0,\quad \partial_{t}V_{\varepsilon}(\tau,x;\tau)=f_{\varepsilon}(\tau,x),
        \end{array}
    \end{equation}
    for $(t,x)\in [\tau,T]\times M$ and $\tau\in [0,T]$. Taking the $L^2$-norm in \eqref{Duhamel1 solution} and using Minkowski's integral inequality, we get
    \begin{equation*}
        \Vert U_{\varepsilon}(t,\cdot)\Vert_{L^2(M)} \leq \Vert W_{\varepsilon}(t,\cdot)\Vert_{L^2(M)} + \int_{0}^{t}\Vert V_{\varepsilon}(t,\cdot;\tau)\Vert_{L^2(M)}\,\d \tau.
    \end{equation*}
    The energy estimate \eqref{Energy estimate} gives
    \begin{align}\label{Estimate U}
        \Vert U_{\varepsilon}(t,\cdot)\Vert_{L^2(M)} \lesssim \Big(1+\Vert a_{\varepsilon}\Vert_{L^{\infty}(M)}\Big)\Big(1+&\Vert b_{\varepsilon}\Vert_{L^{\infty}(M)}\Big) \bigg[\Vert u_{0,\varepsilon}-\Tilde{u}_{0,\varepsilon}\Vert_{H^1(M)} +\\
        & \nonumber\Vert u_{1,\varepsilon}-\Tilde{u}_{1,\varepsilon}\Vert_{L^2(M)} + \int_{0}^{T}\Vert f_{\varepsilon}(\tau,\cdot)\Vert_{L^2(M)}\,\d \tau\bigg],
    \end{align}
    for $t\in[0,T]$, where
    \begin{equation}\label{Estimate f_epsilon}
        \Vert f_{\varepsilon}(\tau,\cdot)\Vert_{L^2(M)} \leq \Vert \Tilde{a}_{\varepsilon} - a_{\varepsilon}\Vert_{L^{\infty}(M)}\Vert \Tilde{u}_{\varepsilon}(\tau,\cdot)\Vert_{L^2(M)} + \Vert \Tilde{b}_{\varepsilon} - b_{\varepsilon}\Vert_{L^{\infty}(M)}\Vert \partial_{t}\Tilde{u}_{\varepsilon}(\tau,\cdot)\Vert_{L^2(M)}.
    \end{equation}
    The nets $(a_{\varepsilon})_{\varepsilon}$ and $(b_{\varepsilon})_{\varepsilon}$ are $L^{\infty}(M)$-moderate by assumption, and $(\Tilde{u}_{\varepsilon})_{\varepsilon}$ is $C_1$-moderate by Theorem \ref{Thm1 existence}. The differences of coefficients and data are negligible. Since a product of moderate and negligible nets is negligible, \eqref{Estimate U} and \eqref{Estimate f_epsilon} give
    \begin{equation*}
        \sup_{t\in[0,T]}\Vert U_{\varepsilon}(t,\cdot)\Vert_{L^2(M)} \le C_k\varepsilon^{k}
    \end{equation*}
    for all $k>0$ and all sufficiently small $\varepsilon$, which proves uniqueness.
\end{proof}

The analogues of Definition \ref{Defn1 uniqueness} and Theorem \ref{Thm1 uniqueness} in the case $d>2$, in the setting of Theorem \ref{Thm2 existence}, read as follows.

\begin{defn}\label{Defn2 uniqueness}
    Let $d>2$. We say that the Cauchy problem \eqref{Equation sing} has a unique very weak solution of type $2$ if, for all families of approximations as in Definition \ref{Defn2 V.W.S} such that the nets $(a_{\varepsilon}-\Tilde{a}_{\varepsilon})_{\varepsilon}$, $(b_{\varepsilon}-\Tilde{b}_{\varepsilon})_{\varepsilon}$, $(u_{0,\varepsilon}-\Tilde{u}_{0,\varepsilon})_{\varepsilon}$ and $(u_{1,\varepsilon}-\Tilde{u}_{1,\varepsilon})_{\varepsilon}$ are, respectively, $L^{d}(M)$-, $L^{d}(M)$-, $H^{2}(M)$- and $H^{1}(M)$-negligible, the net $\big(u_{\varepsilon}(t,\cdot)-\Tilde{u}_{\varepsilon}(t,\cdot)\big)_{\varepsilon}$ is $L^2(M)$-negligible uniformly in $t\in [0,T]$, where $(u_{\varepsilon})_{\varepsilon}$ and $(\Tilde{u}_{\varepsilon})_{\varepsilon}$ solve the corresponding approximating Cauchy problems \eqref{Approximating equation for u} and \eqref{Approximating equation for u tilde}.
\end{defn}

\begin{thm}\label{Thm2 uniqueness}
    Let $d>2$ and assume that $a,b \geq 0$, in the sense that their approximating nets are non-negative. Under the assumptions of Theorem \ref{Thm2 existence}, the very weak solution to the Cauchy problem \eqref{Equation sing} is unique in the sense of Definition \ref{Defn2 uniqueness}.
\end{thm}

\begin{proof}
We argue as in the proof of Theorem \ref{Thm1 uniqueness}, with the same $U_\varepsilon$, $f_\varepsilon$, $W_\varepsilon$ and $V_\varepsilon$, but using the energy estimate \eqref{Energy estimate Ld} for the problems \eqref{Equation1 W} and \eqref{Equation1 V}. It gives
\begin{multline*}
    \Vert U_{\varepsilon}(t,\cdot)\Vert_{L^2(M)} \lesssim \Big(1+\Vert a_{\varepsilon}\Vert_{L^{d}(M)}\Big)^{\frac12} \\ \bigg[\Vert u_{0,\varepsilon}-\Tilde{u}_{0,\varepsilon}\Vert_{H^1(M)} +\Vert u_{1,\varepsilon}-\Tilde{u}_{1,\varepsilon}\Vert_{L^2(M)} \\ + \int_{0}^{T}\Vert f_{\varepsilon}(\tau,\cdot)\Vert_{L^2(M)}\,\d \tau\bigg].
\end{multline*}
By Corollary \ref{cor:Ld},
\begin{equation*}
    \Vert f_{\varepsilon}(\tau,\cdot)\Vert_{L^2(M)} \lesssim \Vert \Tilde{a}_{\varepsilon} - a_{\varepsilon}\Vert_{L^{d}(M)}\Vert \Tilde{u}_{\varepsilon}(\tau,\cdot)\Vert_{H^1(M)} + \Vert \Tilde{b}_{\varepsilon} - b_{\varepsilon}\Vert_{L^{d}(M)}\Vert \partial_{t}\Tilde{u}_{\varepsilon}(\tau,\cdot)\Vert_{H^1(M)},
\end{equation*}
and $\sup_\tau\bigl(\|\Tilde u_\varepsilon(\tau)\|_{H^1}+\|\partial_t\Tilde u_\varepsilon(\tau)\|_{H^1}\bigr)\le\sup_\tau\|\Tilde u_\varepsilon(\tau)\|_2$ is moderate by Theorem \ref{Thm2 existence}. Since $H^2$- and $H^1$-negligibility imply $H^1$- and $L^2$-negligibility, every term is the product of a moderate and a negligible net, and the conclusion follows as before.
\end{proof}

\section{Consistency with classical theory}
We now ask whether, in either of the settings
\begin{equation*}
    a,b\in L^{\infty}(M),\quad
    u_0\in H^1(M),\quad
    u_1\in L^2(M),
\end{equation*}
or, when $d>2$,
\begin{equation*}
    a,b\in
    L^{d}(M),\quad
    u_0\in H^{2}(M),\quad
    u_1\in H^1(M),
\end{equation*}
the very weak solution obtained by regularisation recovers the classical solution of
\begin{equation}\label{Equation coherence}
    \left\{
    \begin{array}{ll}
        u_{tt}(t,x)+\Delta_g u(t,x)+a(x)u(t,x)
        +b(x)u_t(t,x)=0,
        & (t,x)\in[0,T]\times M,\\
        u(0,x)=u_0(x),\qquad u_t(0,x)=u_1(x),
        & x\in M,
    \end{array}
    \right.
\end{equation}
which exists by Lemma \ref{Lemma1}, respectively Lemma \ref{Lemma2}.

\begin{thm}\label{Thm1 coherence}
    Let $a,b\in L^{\infty}(M)$ be non-negative, $u_0 \in H^{1}(M)$ and $u_1 \in L^{2}(M)$. Let $(a_{\varepsilon})_{\varepsilon}$ and $(b_{\varepsilon})_{\varepsilon}$ be non-negative smooth approximations of the coefficients satisfying
    \begin{equation}\label{approx.condition1}
        \lVert a_{\varepsilon} - a\rVert_{L^{\infty}(M)} \rightarrow 0\quad\text{and}\quad \lVert b_{\varepsilon} - b\rVert_{L^{\infty}(M)} \rightarrow 0,
    \end{equation}
    and let $(u_{0,\varepsilon})_{\varepsilon}$ and $(u_{1,\varepsilon})_{\varepsilon}$ be smooth approximations of the initial data with $u_{0,\varepsilon}\to u_0$ in $H^1(M)$ and $u_{1,\varepsilon}\to u_1$ in $L^2(M)$; for instance, their exponential-map-based regularisations (Proposition \ref{prop:exp properties}). Then the very weak solution $(u_{\varepsilon})_{\varepsilon}$ converges to the solution $u$ of \eqref{Equation coherence} given by Lemma \ref{Lemma1} in $C([0,T];L^{2}(M))$ as $\varepsilon \rightarrow 0$.
\end{thm}

\begin{proof}
    Let $(u_{\varepsilon})_{\varepsilon}$ be the very weak solution given by Theorem \ref{Thm1 existence} and $u$ the solution given by Lemma \ref{Lemma1}. Denoting $U_{\varepsilon}:=u_{\varepsilon}-u$, we have that $U_{\varepsilon}$ solves the Cauchy problem
    \begin{equation*}
        \bigg\{
        \begin{array}{l}
        \partial_{t}^2U_{\varepsilon}(t,x) + \Delta_gU_{\varepsilon}(t,x) + a_{\varepsilon}(x)U_{\varepsilon}(t,x) + b_{\varepsilon}(x)\partial_{t}U_{\varepsilon}(t,x)=\Theta_{\varepsilon}(t,x),\\
        U_{\varepsilon}(0,x)=(u_{0,\varepsilon}-u_0)(x),\quad \partial_{t}U_{\varepsilon}(0,x)=(u_{1,\varepsilon}-u_1)(x),
        \end{array}
    \end{equation*}
    where
    \begin{equation*}
        \Theta_{\varepsilon}(t,x):= -\big(a_{\varepsilon}(x)-a(x)\big)u(t,x) - \big(b_{\varepsilon}(x)-b(x)\big)\partial_{t}u(t,x).
    \end{equation*}
    Arguing with Duhamel's principle and \eqref{Energy estimate} as in the proof of Theorem \ref{Thm1 uniqueness}, we obtain
    \begin{multline*}
        \Vert U_{\varepsilon}(t,\cdot)\Vert_{L^2(M)} \lesssim \Big(1+\Vert a_{\varepsilon}\Vert_{L^{\infty}}\Big)\Big(1+\Vert b_{\varepsilon}\Vert_{L^{\infty}}\Big)\\ \bigg[\Vert u_{0,\varepsilon}-u_{0}\Vert_{H^1(M)} + \Vert u_{1,\varepsilon}-u_{1}\Vert_{L^2(M)}\\ +\int_0^T\|\Theta_\varepsilon(\tau,\cdot)\|_{L^2(M)}\,\d\tau\bigg],
    \end{multline*}
    where
    \begin{multline*}
        \Vert \Theta_{\varepsilon}(\tau,\cdot)\Vert_{L^2(M)} \leq \Vert a_{\varepsilon} - a\Vert_{L^{\infty}(M)}\Vert u(\tau,\cdot)\Vert_{L^2(M)} \\+ \Vert b_{\varepsilon} - b\Vert_{L^{\infty}(M)}\Vert \partial_{t}u(\tau,\cdot)\Vert_{L^2(M)}.
    \end{multline*}
    By \eqref{approx.condition1}, $\Vert a_{\varepsilon}\Vert_{L^{\infty}(M)}$ and $\Vert b_{\varepsilon}\Vert_{L^{\infty}(M)}$ are bounded uniformly for small $\varepsilon$, and $\sup_\tau(\Vert u(\tau,\cdot)\Vert_{L^2(M)}+\Vert \partial_{t}u(\tau,\cdot)\Vert_{L^2(M)})<\infty$ by Lemma \ref{Lemma1}. Together with \eqref{approx.condition1} and the convergence of the initial data, this shows that $\sup_{t\in[0,T]}\Vert U_{\varepsilon}(t,\cdot)\Vert_{L^2(M)} \rightarrow 0$ as $\varepsilon\rightarrow 0$.
\end{proof}

In the case when the solution exists in the sense of Lemma \ref{Lemma2}, the consistency theorem reads as follows.

\begin{thm}\label{Thm2 coherence}
    Let $d>2$. Assume that $a,b\in L^{d}(M)$ are non-negative and that $u_0 \in H^{2}(M)$ and $u_1 \in H^{1}(M)$. Let $(a_{\varepsilon})_{\varepsilon}$, $(b_{\varepsilon})_{\varepsilon}$, $(u_{0,\varepsilon})_{\varepsilon}$ and $(u_{1,\varepsilon})_{\varepsilon}$ be the exponential-map-based regularisations of $a$, $b$, $u_0$ and $u_1$ or, more generally, smooth approximations with $a_\varepsilon,b_\varepsilon\ge0$ and
    \begin{equation}\label{approx.condition2}
        \|a_\varepsilon-a\|_{L^d(M)}+\|b_\varepsilon-b\|_{L^d(M)}+\|u_{0,\varepsilon}-u_0\|_{H^1(M)}+\|u_{1,\varepsilon}-u_1\|_{L^2(M)}\longrightarrow0 .
    \end{equation}
    Then the net $(u_{\varepsilon})_{\varepsilon}$ converges to the solution $u$ of \eqref{Equation coherence} given by Lemma \ref{Lemma2} in $C([0,T];L^{2}(M))$ as $\varepsilon \rightarrow 0$.
\end{thm}

\begin{proof}
For the exponential-map-based regularisations, \eqref{approx.condition2} holds by Proposition \ref{prop:exp properties} (1)--(3). Let $U_\varepsilon=u_\varepsilon-u$ and $\Theta_\varepsilon$ be as in the proof of Theorem \ref{Thm1 coherence}. By Duhamel's principle and \eqref{Energy estimate Ld},
\begin{multline*}
    \Vert U_{\varepsilon}(t,\cdot)\Vert_{L^2(M)} \lesssim \Big(1+\Vert a_{\varepsilon}\Vert_{L^{d}(M)}\Big)^{\frac12} \bigg[\Vert u_{0,\varepsilon}-u_{0}\Vert_{H^1(M)} + \Vert u_{1,\varepsilon}-u_{1}\Vert_{L^2(M)}\\ +\int_0^T\|\Theta_\varepsilon(\tau,\cdot)\|_{L^2(M)}\,\d\tau\bigg],
\end{multline*}
and, by Corollary \ref{cor:Ld},
\begin{equation*}
    \Vert \Theta_{\varepsilon}(\tau,\cdot)\Vert_{L^2(M)} \lesssim \Vert a_{\varepsilon} - a\Vert_{L^{d}(M)}\Vert u(\tau,\cdot)\Vert_{H^1(M)} + \Vert b_{\varepsilon} - b\Vert_{L^{d}(M)}\Vert \partial_{t}u(\tau,\cdot)\Vert_{H^1(M)}.
\end{equation*}
By Lemma \ref{Lemma2}, $u\in C([0,T];H^2(M))\cap C^1([0,T];H^1(M))$, so $\sup_\tau(\|u(\tau)\|_{H^1}+\|\partial_tu(\tau)\|_{H^1})<\infty$, and $\|a_\varepsilon\|_{L^d}$ is bounded for small $\varepsilon$. Hence \eqref{approx.condition2} gives $\sup_{t\in[0,T]}\|U_\varepsilon(t)\|_{L^2(M)}\to0$.
\end{proof}

\begin{rem}
    Condition \eqref{approx.condition1} holds, in particular, for the exponential-map-based regularisations of continuous coefficients: by Proposition \ref{prop:exp properties}(2), $\|f_\varepsilon-f\|_{L^\infty(M)}\le\sup_{d_g(x,y)\le\varepsilon r_0}|f(x)-f(y)|\to0$ for $f\in C(M)$. For general $L^\infty$ coefficients, \eqref{approx.condition1} may fail for every regularisation, whereas in the $L^d$ setting of Theorem \ref{Thm2 coherence} the required convergence always holds for the exponential-map-based regularisation.
\end{rem}

\section{Conclusion}
In this paper, we have developed the theory of very weak solutions for a class of wave equations with irregular coefficients on compact Riemannian manifolds. Our main motivation was to extend the applicability of the very weak solution framework to a geometric setting in which the coefficients may be too singular for the classical theory to apply, including coefficients of $\delta$-type.

To overcome the absence of a global translation structure on a general Riemannian manifold, we used a Friedrichs-type regularisation procedure based on the exponential map. We have shown that it converges in the natural topologies, preserves positivity, and yields moderate nets for arbitrary distributions, so that it provides a natural analogue of the Friedrichs regularisation in the Euclidean setting.

The present work opens several directions for further investigation. It would be interesting to extend the analysis to non-compact Riemannian manifolds, manifolds with boundary, and more general hyperbolic systems.

\section{Declarations}
\subsection{Ethics approval and consent to participate}
Not applicable.

\subsection{Consent for publication} The authors give their consent for the publication of this manuscript.

\subsection{Availability of data and materials}
\subsubsection{Third party material} All of the material is owned by the authors, and no permissions are required.
\subsubsection{Data Availability Statement}
No data are associated with this manuscript.

\subsection{Competing interests}
The authors declare that they have no known competing financial interests or personal relationships that could have appeared to influence the work reported in this paper.

\subsection{Funding} This research was funded by the Science Committee of the Ministry of Education and Science of the Republic of Kazakhstan (Grant No. AP27508473), by the Methusalem programme of the Ghent University Special Research Fund (BOF) (Grant number 01M01021). MR is also supported by EPSRC grant UKRI3645 and by FWO grant G083525N.

\subsection{Authors' contributions}
\begin{itemize}
    \item[-] \textbf{Michael Ruzhansky:} Supervision, investigation.
    \item[-] \textbf{Mohamed Bekiri:} Investigation, Writing, Reviewing, Editing.
    \item[-] \textbf{Mohammed Elamine Sebih:} Investigation, Writing, Reviewing, Editing.
    \item[-] \textbf{Niyaz Tokmagambetov:} Investigation, Reviewing, Editing.
\end{itemize}


\begin{thebibliography}{99}

\bibitem[ART19]{ART19} A. Altybay, M. Ruzhansky, N. Tokmagambetov. \newblock Wave equation with distributional propagation speed and mass term: Numerical simulations. \newblock {\it Appl. Math. E-Notes}, 19 (2019), 552-562.

\bibitem[ARST21a]{ARST21a} A. Altybay, M. Ruzhansky, M. E. Sebih, N. Tokmagambetov. \newblock Fractional Klein-Gordon equation with singular mass. \newblock {\it Chaos, Solitons and Fractals}, 143 (2021) 110579.

\bibitem[ARST21b]{ARST21b} A. Altybay, M. Ruzhansky, M. E. Sebih, N. Tokmagambetov. \newblock Fractional Schr\"{o}dinger equation with singular potentials of higher order. \newblock {\it Rep. Math. Phys.}, 87 (1) (2021) 129-144.

\bibitem[ARST21c]{ARST21c} A. Altybay, M. Ruzhansky, M. E. Sebih, N. Tokmagambetov. \newblock The heat equation with strongly singular potentials. \newblock {\it Applied Mathematics and Computation}, 399 (2021) 126006.

\bibitem[Aub76]{Aub76} T. Aubin. \newblock \'{E}quations diff\'{e}rentielles non lin\'{e}aires et probl\`{e}me de Yamabe concernant la courbure scalaire.
\newblock {\it J. Math. Pures Appl.}, 55 (1976), 269--296.

\bibitem[Aub98]{Aub98} T. Aubin.
\newblock Some nonlinear problems in Riemannian geometry.
\newblock {\it Springer}, 1998.

\bibitem[BLO22]{BLO22} R. Blommaert, S. Lazendić, L. Oparnica. \newblock The Euler-Bernoulli equation with distributional coefficients and forces. \newblock {\it Computers and Mathematics with Applications}, 123 (2022) 171-183.

\bibitem[CDRT23]{CDRT23} M. Chatzakou,  A. Dasgupta, M. Ruzhansky, A. Tushir. \newblock Discrete heat equation with irregular thermal conductivity and tempered distributional data. \newblock {\it Proc. Roy. Soc. of Edinburgh Section A: Mathematics}, 1-24 (2023).

\bibitem[CRT21]{CRT21} M. Chatzakou, M. Ruzhansky, N. Tokmagambetov. \newblock Fractional Klein-Gordon equation with singular mass. II: Hypoelliptic case. \newblock {\it Complex Var. Elliptic Equ.} 67:3, 615-632 (2021).

\bibitem[CRT22a]{CRT22a} M. Chatzakou, M. Ruzhansky, N. Tokmagambetov. \newblock The heat equation with singular potentials. II: Hypoelliptic case. \newblock {\it Acta Appl. Math.}, (2022), 179:2.

\bibitem[CRT22b]{CRT22b} M. Chatzakou, M. Ruzhansky, N. Tokmagambetov. \newblock Fractional Schrödinger equations with singular potentials of higher order. II: Hypoelliptic case. \newblock {\it Rep. Math. Phys.}, 89 (2022), 59-79.

\bibitem[DR14a]{DR14a} J. Delgado, M. Ruzhansky.
\newblock Schatten classes on compact manifolds: kernel conditions. \newblock {\it J. Funct. Anal.}, 267 (2014), 772--798.

\bibitem[DR14b]{DR14b} J. Delgado, M. Ruzhansky.
\newblock Kernel and symbol criteria for Schatten classes and $r$-nuclearity
on compact manifolds.
\newblock {\it Comptes Rendus Math\'ematique}, 352(10) (2014), 779--784.

\bibitem[DR18]{DR18} J. Delgado, M. Ruzhansky.
\newblock Fourier multipliers, symbols, and nuclearity on compact manifolds. \newblock {\it J. Anal. Math.}, 135(2) (2018), 757-800.

\bibitem[DRT17]{DRT17} J. Delgado, M. Ruzhansky, N. Tokmagambetov.
\newblock Schatten classes, nuclearity and nonharmonic analysis on compact manifolds with boundary.
\newblock {\it J. Math. Pures Appl.}, 107(6) (2017), 758--783.

\bibitem[ER18]{ER18} M. R. Ebert, M. Reissig. \newblock Methods for Partial Differential Equations. \newblock {\it Birkhäuser}, 2018.

\bibitem[Gar21]{Gar21} C. Garetto. \newblock On the wave equation with multiplicities and space-dependent irregular coefficients.
\newblock {\it Trans. Amer. Math. Soc.}, 374 (2021), 3131-3176.

\bibitem[GLO21]{GLO21} S. Gordić, T. Levajković, L. Oparnica. \newblock Stochastic parabolic equations with singular potentials.
\newblock {\it Chaos, Solitons and Fractals}, 151 (2021), 111245.

\bibitem[GR15]{GR15} C. Garetto, M. Ruzhansky. \newblock Hyperbolic second order equations with non-regular time dependent coefficients.
\newblock {\it Arch. Rational Mech. Anal.}, 217 (2015), no. 1, 113--154.

\bibitem[Heb96]{Heb96} E. Hebey.
\newblock Sobolev spaces on Riemannian manifolds. \newblock {\it Lecture Notes in Math.}, \newblock 1635, Springer, 1996.

\bibitem[Heb97]{Heb97} E. Hebey.
\newblock Introduction \`a l'analyse non lin\'{e}aire sur les vari\'{e}t\'{e}s.
\newblock {\it Fondations}, Diderot \'{E}diteur, Paris, 1997.

\bibitem[KN63]{KN63}
S. Kobayashi and K. Nomizu.
\newblock {\it Foundations of Differential Geometry}, Vol. I.
\newblock Wiley-Interscience, New York, 1963.

\bibitem[LP87]{LP87} J. M. Lee, T. H. Parker. \newblock The Yamabe problem.
\newblock {\it Bull. Amer. Math. Soc. (N.S.)}, 17 (1987), 37--91.

\bibitem[MRT19]{MRT19} J. C. Munoz, M. Ruzhansky and N. Tokmagambetov. \newblock Wave propagation with irregular dissipation and applications to acoustic problems and shallow water. \newblock {\it Journal de Math\'ematiques Pures et Appliqu\'ees}. 123 (2019), 127-147.

\bibitem[Paz83]{Paz83} A. Pazy. \newblock Semigroups of Linear Operators and Applications to Partial Differential Equations. \newblock {\it Applied Mathematical Sciences 44, Springer, New York}, 1983.

\bibitem[RSY24]{RSY24} M. Ruzhansky, S. Shaimardan, A. Yeskermessuly. \newblock Wave equation for Sturm-Liouville operator with singular potentials. \newblock {\it J. Math. Anal. Appl.}, Volume 531, Issue 1, Part 2, 2024,
127783.

\bibitem[RT17a]{RT17a} M. Ruzhansky, N. Tokmagambetov. \newblock Very weak solutions of wave equation for Landau Hamiltonian with irregular electromagnetic field. \newblock {\it Lett. Math. Phys.}, 107 (2017) 591-618.

\bibitem[RT17b]{RT17b} M. Ruzhansky, N. Tokmagambetov. \newblock Wave equation for operators with discrete spectrum and irregular propagation speed. \newblock {\it Arch. Rational Mech. Anal.}, 226 (3) (2017) 1161-1207.

\bibitem[RST24]{RST24} M. Ruzhansky, M. E. Sebih, N. Tokmagambetov. \newblock Fractional wave equation with irregular mass and dissipation. \newblock {\it Z. Angew. Math. Phys.}, 75, 184 (2024).

\bibitem[RY22]{RY22} M. Ruzhansky, A. Yeskermessuly. \newblock Wave equation for Sturm-Liouville operator with singular intermediate coefficient and potential. \newblock {\it Bull. Malays. Math. Sci. Soc.}, 46, 195 (2023).

\bibitem[Sch54]{Sch54} L. Schwartz. \newblock Sur l’impossibilité de la multiplication des distributions. \newblock {\it C. R. Acad. Sci. Paris}, 239 (1954) 847–848.

\bibitem[SSA26]{SSA26} M. E. Sebih, S. Shaimardan, I. Ali. \newblock On the $q$-analogue of Duhamel's principle. \newblock {\it Preprint}, 	arXiv:2603.14274 (2026).

\bibitem[SW22]{SW22} M. E. Sebih, J. Wirth. \newblock On a wave equation with singular dissipation. \newblock {\it Math. Nachr.}, 295 (2022): 1591–1616.

\bibitem[Yam60]{Yam60} H. Yamabe.
\newblock On the deformation of Riemannian structures on compact manifolds.
\newblock {\it Osaka Math. J.}, 12 (1960), 21--37.

\end{thebibliography}
\end{document}